\documentclass[11pt,letterpaper,oneside]{amsart}
\usepackage[a4paper, left=2.6cm, right=2.6cm, bottom=2.6cm,top=2.6cm]{geometry}
\usepackage{mathscinet}
\usepackage{amsmath, amsfonts, amssymb, amsthm}
\usepackage{xcolor}
\usepackage{verbatim}
\definecolor{blue}{rgb}{0,0.5,0.5}
\definecolor{ocean}{rgb}{0.00,0.26,0.50}
\usepackage[colorlinks = true, linkcolor=blue, citecolor=ocean]{hyperref}
\newtheorem{theorem}{Theorem}[section]
\newtheorem{proposition}[theorem]{Proposition}
\newtheorem{definition}[theorem]{Definition}
\newtheorem{remark}[theorem]{Remark}

\newtheorem{example}[theorem]{Example}

\newtheorem{corollary}[theorem]{Corollary}
\newtheorem{lemma}[theorem]{Lemma}

  \newtheorem*{mainthm1}{\textbf{Theorem}~\ref{main theorem}}

\title[A topological characterization of LC relatively hyperbolic groups]{A Topological Characterization of Locally Compact Relatively Hyperbolic Groups}
\author{Swarnali Datta and Ravi Tomar}

\address{Department of Mathematics,
Indian Institute of Technology Roorkee,
Uttarakhand 247667, India}
\email{swarnali\_d1@ma.iitr.ac.in}

\address{Beijing International Center for Mathematical Research, Peking University, No. 5 Yiheyuan Road, Haidian District, Beijing, P.R.China 100871}
\email{ravitomar547@gmail.com}

\begin{document}
\maketitle

\begin{abstract}
   We characterize locally compact relatively hyperbolic groups in terms of geometrically finite convergence actions. This generalizes Yaman's theorem for discrete relatively hyperbolic groups and provides a relative analog of Carette--Dreesen's characterization of locally compact hyperbolic groups. As an application, we prove a combination theorem for finite acylindrical graphs of relatively hyperbolic locally compact groups.
\end{abstract}
\subjclass{\it 2020 Mathematics Subject Classification:} Primary 20F65, 20F67; Secondary 20F69, 22D05
\setcounter{tocdepth}{2}
\tableofcontents
\section{Introduction} 

Gehring--Martin \cite{gehring-martin}  introduced the notion of a convergence group to axiomatize the essential dynamical properties of a Kleinian group acting on the ideal sphere of (real) hyperbolic space. The original paper thus speaks only of actions on topological spheres, though most of the theory would seem to carry over to compact Hausdorff spaces. Later, this notion was generalized to groups acting on compact Hausdorff spaces by several authors, including Tukia, Freden, and Bowditch \cite{tukia, freden1994negatively,freden,bowditch-cgnce}. The class of convergence groups contains hyperbolic groups introduced by Gromov \cite{gromov-hypgps}.
Indeed, any group acting properly discontinuously on a proper hyperbolic space induces a convergence group action on the Gromov boundary of the space (see \cite{bowditch-cgnce}). Bowditch \cite{bowditch-jams} subsequently characterized (discrete) hyperbolic groups in terms of their actions on a compact Hausdorff space as uniform convergence groups, i.e. every limit point is conical.

The notion of geometrical finiteness originated in the work of Ahlfors \cite{ahlfors1966fundamental} on Kleinian groups. Beardon--Maskit \cite{beardon1974limit} later proved that, for Kleinian groups, geometrical finiteness is equivalent to the condition that every limit point is either conical or bounded parabolic. 
Motivated by that, in \cite{bowditch-relhyp}, Bowditch defined relatively hyperbolic groups in terms of geometrically finite convergence group action. Further, using the technique of \cite{bowditch-jams}, Yaman \cite{yaman-relhyp} characterizes relatively hyperbolic groups in terms of the geometrically finite convergence action on compact metrizable Hausdorff spaces.

This article is part of a program to generalize geometric techniques in the study of discrete groups to a larger class of locally compact groups. There has been growing interest in extending the coarse geometric framework of discrete hyperbolic groups to the setting of TDLC groups, which naturally arise as automorphism groups of locally finite graphs and buildings, algebraic groups over non-Archimedean local fields, and other non-discrete contexts, see the work of Kr\"{o}n--M\"{o}ller \cite{kron-moller}, Baumgartner--M\"{o}ller--Willis \cite{baumgartner-moller-willis-flatrank-one}, Carette--Dreesen \cite{mathieu-dennis-locally-compact-convergence}, Caprace--Cornulier--Monod--Tessera \cite{ccmt}, Arora--Castellano--Cook--Mart\'{\i}nez Pedroza \cite{arora-castellano-pedroja}, see also \cite{arora-pedroja, combination-theorem, combinationlocallyquasiconvexhyperbolic,tomar-mandal,mandal-tomar-qi-invariance}, and references there in. For discrete relatively hyperbolic groups, Bowditch \cite{bowditch-relhyp} gave two definitions, one dynamical and the other geometrical, and proved their equivalence. In \cite{arora-pedroja}, Arora--Mart\'{\i}nez Pedroza defined relative hyperbolicity for locally compact groups in terms of an action on a fine hyperbolic graph. Motivated by \cite{bowditch-relhyp} (see also \cite{ccmt}), we give another definition for locally compact relatively hyperbolic groups in terms of their actions on proper hyperbolic spaces (Definition \ref{defn-rel-hyp-convergence-groups}), and we prove the equivalence of these two definitions in Theorem \ref{rhg-1} and \ref{rhg-2}. In \cite{mathieu-dennis-locally-compact-convergence}, Carette--Dreesen characterized locally compact hyperbolic groups as a uniform convergence group acting on a compact Hausdorff space. This leads to the natural question of whether or not Yaman's topological characterization (\cite{yaman-relhyp}) generalizes to the class of locally compact relatively hyperbolic groups. The main objective of this article is to give such a characterization for locally compact relatively hyperbolic groups. More precisely, we prove the following theorem:

\begin{theorem}\label{main theorem}
Suppose $G$ is a compactly generated locally compact group that acts on a non-empty perfect compact metrizable space $M$ as a geometrically finite convergence group. If the quotient of the set of bounded parabolic points by $G$ is finite, then $G$ is hyperbolic relative to the collection of maximal parabolic subgroups of $G$, and $M$ is $G$-equivariantly homeomorphic to the Bowditch boundary of $G$.
\end{theorem}

For a detailed account of locally compact convergence groups, one is referred to Section \ref{section 3}. For a discrete convergence group, it is well known that the set of conical limit points does not intersect the set of parabolic points (see \cite{tukiaconical, bowditch-cgnce}). However, for non-discrete convergence groups, a conical limit point can also be a parabolic point \cite[Section 6]{mathieu-dennis-locally-compact-convergence}. In Proposition \ref{proposition:bounded-parabolic-is-not-conical}, we see that this is not the case for bounded parabolic points, whose proof is different from the corresponding result in the discrete setting. This is the crucial result in generalizing Yaman's technique to the broader class of locally compact groups.

From the definition of relative hyperbolicity (Definition \ref{defn-rel-hyp-convergence-groups}) and Theorem \ref{main theorem}, we immediately have the following.

\begin{corollary}\label{corollary-rel-iff-m_nc-finite}
    Let $G$ be a compactly generated locally compact group. Then, $G$ is relatively hyperbolic if and only if there exists a non-empty perfect compact metrizable space $M$ on which $G$ acts as a geometrically finite convergence group such that the quotient of the set of bounded parabolic points by $G$ is finite.                      \qed 
\end{corollary}

In \cite{gerasimov2009expansive}, Gerasimov proved that if $G$ is a finitely generated discrete convergence group acting on a compact Hausdorff space with $\Theta_2(M)/G$ compact, then the stabilizers of bounded parabolic points are finitely generated and undistorted, where $\Theta_2(M)$ is the set of distinct ordered pairs of $M$. Thus, in \cite[Theorem 0.1]{yaman-relhyp} and \cite[Definition 1]{bowditch-relhyp}, we can remove the hypothesis that maximal parabolic subgroups are finitely generated. Using a completely different technique and with fewer hypotheses, we prove an analog of Gerasimov's result for locally compact convergence groups. As far as we know, this is new even in the discrete setting.

\begin{theorem}\label{theorem:maximal-parabolic-open-compactly-generated}
    Let $G$ be a compactly generated locally compact group acting as a convergence group on a non-empty compact metrizable space $M$ with $|M|\geq 3$. If $p$ is a bounded parabolic point of $M$, then $Stab_G(p)$ is open, compactly generated, and undistorted in $G$.    
\end{theorem}

One of the central themes of geometric
group theory is to prove combination theorems for groups having negative curvature properties. Bestvina--Feighn \cite{bestvinahp} proved a celebrated combination theorem for a finite graph
of hyperbolic groups. Motivated by the work of Bestvina--Feighn, several authors proved combination theorems for graphs of hyperbolic and relatively hyperbolic groups \cite{ilyakapovichcomb,dahmani-comb,mahan-reeves,mahan-sardar,martin1,tomar,tomar-rel-acyl} and references therein. Following Dahmani's machinery \cite{dahmani-comb}, we prove the following combination theorem for locally compact relatively hyperbolic groups.
\begin{theorem}\label{theorem:acyl-combination-theorem}
    Let $(\mathcal G,\mathcal Z)$ be a finite graph of groups such that the vertex groups are locally compact relatively hyperbolic and the edge groups are full relatively quasiconvex in the adjacent vertex groups. Then, we have the following:
    \begin{enumerate}
        \item If the action of the fundamental group $\Gamma$ of $(\mathcal G,\mathcal Z)$ on the Bass--Serre tree of $(\mathcal G,\mathcal Z)$ is acylindrical, then $\Gamma$ is hyperbolic relative to the images of the maximal parabolic subgroups in the vertex groups.
        \item Suppose $G$ is a locally compact group hyperbolic relative to $\mathcal P$ and $A$ is any locally compact group. Then, for any $P\in\mathcal P$, $\Gamma=G\ast_P A$ is hyperbolic relative to $\mathcal P\setminus\{P\}\cup A$.
    \end{enumerate}  
\end{theorem}
For the terminology in the previous theorem, one is referred to Section \ref{section 7}.

\vspace{.2cm}

{\bf Discrete vs. non-discrete case.} In the case of discrete convergence groups, the assumption in the hypothesis of \cite[Theorem 0.1]{yaman-relhyp} that the quotient of the set of bounded parabolic points by the group is finite can be omitted by \cite[Theorem 1B]{tukiaconical}. But in the non-discrete case, we cannot remove that hypothesis since the proof of \cite[Theorem 1B]{tukiaconical} cannot be generalized straightforwardly. In the discrete case, Yaman \cite{yaman-relhyp} and Bowditch \cite{bowditch-relhyp} assumed that the maximal parabolic subgroups are finitely generated, which can be removed by a theorem of Gerasimov \cite{gerasimov2009expansive}. In our setup, we have Theorem \ref{theorem:maximal-parabolic-open-compactly-generated} and hence we do not have to assume the compact generation of the maximal parabolic subgroups.

Another key distinction is that, in a discrete convergence group, every infinite sequence has a collapsing subsequence. This need not be true for non-discrete convergence groups, as an infinite sequence may not be wandering. To prove results related to locally compact convergence groups, we often show that the infinite sequence produced in the proof is wandering. Since not every infinite sequence is wandering, the results on convergence groups do not carry over in the locally compact setting. In the same spirit, we modify the definition of parabolic and loxodromic elements, parabolic and maximal parabolic subgroups, and related results in this setting. For discrete convergence groups, it is well-known that a conical limit point is not a parabolic point. In the non-discrete case, this may not be true. However, by Proposition \ref{proposition:bounded-parabolic-is-not-conical}, we can see that a bounded parabolic point cannot be a conical limit point. This is one of the important results of the paper, which is used frequently throughout the paper.

In Section \ref{section 4}, while constructing the required annulus system, we need to use the convergence property, i.e. every wandering sequence has a convergent subsequence. In Yaman's technique, in most of the results, she obtained infinite sequences and then the convergence property was used. However, in our setup, we cannot use this technique; hence, we have to use a bounded family of annuli instead of a finite family. In the discrete setting, the set of bounded parabolic points is countable, which may not be true in our setup. In Section \ref{section 5}, we need the countability of the set of bounded parabolic points to prove Theorem \ref{rhg-2}; however, we can bypass it due to the fact that the quotient of the set of bounded parabolic points is finite. In Section \ref{section 6}, we need to construct a Cayley-Abels graph which is hyperbolic and fine. To show fineness, we have to modify a result in \cite{bowditch-cantor}.

{\em Organization of the paper:} In Section \ref{section 2}, we fix notations, recall key definitions, and provide brief introductions to various coarse geometric tools. 
In the same section, we make several observations and prove some results that are important to us, like Lemma \ref{compact set lies inside some K_n}, Lemma \ref{Non-compact subgroup contains wandering seq}, Lemma \ref{Pi is countable} and Proposition \ref{existence of a cayley-abels graph with infinite degree vertices}. Section \ref{section 3} establishes various relevant results related to locally compact convergence groups and limit sets of their subgroups, which are used throughout the paper. This section also includes the proof of Theorem \ref{theorem:maximal-parabolic-open-compactly-generated}. In Section \ref{section 4}, we give a construction of a system of annuli on a compact metrizable Hausdorff space $M$ on which a locally compact group acts as a convergence group satisfying the hypothesis of Theorem \ref{main theorem}, and a path hyperbolic quasimetric on the space of distinct triples of $M$ union the set of bounded parabolic points of $M$. Section \ref{section 5} gives the equivalence of two definitions of relative hyperbolicity for locally compact groups. Section \ref{section 6} gives the proof of the main result, that is, Theorem \ref{main theorem}. In Section \ref{section 7}, we conclude by proving a combination theorem for locally compact relatively hyperbolic groups.
\vspace{.2cm}

{\bf AI Disclosure.} Artificial Intelligence tools were used for literature survey and understanding some results of various articles referred to here. They were not used to develop and write any mathematical argument used in this article.  The authors take full responsibility for the content and correctness of the paper.

%%%%%%%%%%%%%%%%%%%%%%%%%%%%%%%%%%%%%%%%%%%%%%%%%%%%%%%%%%%%%%%%%%%%%%%%%%%%%%%%%%%%%%%%%%%%%%%%%%%%%%%%%%%%%%%%%%%%%%%%%%%%%%%%%%%%%%%%%%%%%%%%%%%%%%%%%%%%%%%
\section{Background}\label{section 2}
In this section, we introduce the notations and recall the basic definitions and results that will be used throughout the paper. We adopt the following standard conventions:
\begin{enumerate}
\item All topological groups are compactly generated, second countable, and Hausdorff.
\item All actions of a topological group on a topological space are assumed to be continuous and by homeomorphisms. Groups act on graphs by isometries.
\item All homomorphisms between topological groups are continuous.
\end{enumerate}

\subsection{Locally compact topological groups and coarse geometry}\hfill

Throughout the paper, the interior of a subset $A$ of a topological space $X$ will be denoted by $\mathrm{int}A$.

\begin{definition}
    Let $X$ be a topological space. A sequence $\{K_n\}_n$ of compact subsets of $X$ is called an {\em exhaustion by compact sets} of $X$ if $X= \bigcup_{n}K_n$ and $K_n \subseteq$ $\mathrm{int}(K_{n+1})$ for each $n$.
\end{definition}

\begin{lemma}\label{compact exhaustion}\cite[Proposition 4.76]{lee2000introduction}
    A second countable locally compact Hausdorff space admits an exhaustion by compact sets.
\end{lemma}

We record the following lemma, which will be used in the later section.
\begin{lemma}\label{compact set lies inside some K_n}
    Let $\{K_n\}_n$ be an exhaustion by compact sets of a topological space $X$. Then any compact set in $X$ lies in some $K_n$.
\end{lemma}
\begin{proof}
    Let $K$ be a compact set in $X$. Since $X= \bigcup_{n}K_n$, $K \subseteq \bigcup_{n}K_{n}$. Also, since $K_n \subseteq \mathrm{int}K_{n+1}$ for each $n$, $K \subseteq \bigcup_{n}\mathrm{int}K_{n+1}$. Therefore, $\{\mathrm{int}K_{n+1}\}$ is an open cover of $K$, which has a finite subcover, since $K$ is compact. Therefore, $K \subseteq \mathrm{int}K_{n_1+1} \cup \cdots \cup \mathrm{int}K_{n_r+1}$ for finitely many indices $n_1< \cdots <n_r$. This implies that $K\subseteq K_{n_r+1}$, and hence we are done.
\end{proof}

\begin{definition}\cite[Definition 10]{mathieu-dennis-locally-compact-convergence}\label{defn-wandering-seqeunce}
    A sequence $\{x_n\}_n$ in a topological space $X$ is called {\em wandering} if, for any compact subset $K \subseteq X$, there exists $N\in\mathbb N$ such that $x_n\in X\setminus K$ for $n\geq N$.
\end{definition}

\begin{lemma}\label{Non-compact subgroup contains wandering seq}
        Let $G$ be a locally compact group and $H$ be a subgroup of $G$ which is not relatively compact. Then $H$ contains a wandering sequence.
\end{lemma}

\begin{proof}
        By Lemma \ref{compact exhaustion}, $G$ has an exhaustion by compact sets, i.e. $G=\bigcup_{i=1}^{\infty}F_i$ and $F_i \subseteq \mathrm{int} F_{i+1}$ for each $i$, $F_i$'s are compact in $G$. If $H \subseteq F_i$ for some $i$, then $\overline H \subseteq F_i$, which implies that $\overline H$ is compact, a contradiction. Therefore, for each $i$, we can choose $h_i \in H \setminus F_i$. Let $F$ be any compact set in $G$. Then, by Lemma \ref{compact set lies inside some K_n}, $F \subseteq F_N$ for some $N \in \mathbb N$. Therefore, for $i >N$, $F \subseteq F_N \subseteq F_i$ and $h_i \notin F_i$, which implies that $h_i \notin F$ for all $i>N$. Hence, $\{h_i\}_i$ is wandering.
\end{proof}

\begin{lemma}\label{coset rep. of open subgroup is wandering}
    Let $H$ be an open subgroup of a topological group $G$. If $\{g_n\}_n$ is an infinite sequence of pairwise distinct coset representatives of $H$ in $G$, then $\{g_n\}_n$ is wandering.
\end{lemma}

\begin{proof}
    Let, if possible, $\{g_n\}_n$ is not wandering. Then there is a compact set $F$ in $G$ such that $g_n \in F$ for all sufficiently large $n$. Since $H$ is open, the cosets of $H$ in $G$ form an open cover of $G$, hence of $F$ as well. Since $F$ is compact, this open cover has a finite subcover, say $a_1H, \cdots, a_kH$. Then, for any $g_n \in F$, $g_n \in a_iH$ for some $i \in \{1, \cdots, k\}$. This implies that, up to passing to a subsequence, for all $n$, $g_nH=a_iH$ for some $i$. This is a contradiction as the cosets $g_nH$ are pairwise distinct. Hence $\{g_n\}_n$ is wandering.
\end{proof}

\begin{lemma}\label{Pi is countable}
        Suppose $G$ is a compactly generated group that acts on a topological space $X$. Let $Y \subseteq X$ be such that $Y$ has finitely many orbits under the action of $G$ and the stabilizer of each point of $Y$ is open. Then $Y$ is countable.
\end{lemma}
\begin{proof}
        Let $y_1, \cdots, y_n$ be the orbit representatives of $Y$ under the action of $G$. By the orbit-stabilizer theorem, there is a bijection from $Gy_i$ to $G/Stab_G(y_i)$ for each $i$. Since $Stab_G(y_i)$ is open, $G/Stab_G(y_i)$ is countable for each $i$ by \cite[Proof of Lemma 2.2]{combination-theorem}. Therefore $Gy_i$ is countable for each $i$ and hence $Y= \bigcup_{i=1}^n Gy_i$ is countable.
\end{proof}
    
\begin{definition}
The action of a topological group $G$ on a topological space $X$ is said to be \emph{proper} if, for every compact subset $K\subseteq X$, the set
$\{g\in G:gK\cap K\neq\varnothing\}$ is relatively compact in $G$.
\end{definition}

We now recall some standard notions from coarse geometry and fix the notation that will be used later. Let $X$ be a metric space. For $x,y\in X$, we denote their distance by $d_X(x,y)$, or simply by $d(x,y)$ when the ambient space is clear. For $x\in X$ and $r\geq 0$, let $B_r(x)$ denote the closed ball of radius $r$ centered at $x$. For a subset $A\subseteq X$ and $D\geq 0$, its closed $D$-neighborhood is denoted by
$N_D(A)$ and defined as $\{x\in X:d(x,a)\leq D\text{ for some }a\in A\}$. For subsets $A,B\subseteq X$, we define $d_X(A,B)=\inf\{d_X(a,b):a\in A,\ b\in B\}$. The \emph{Hausdorff distance} between $A$ and $B$ is defined by $$d^{\mathrm{Haus}}(A,B):=\inf\{D\geq 0:A\subseteq N_D(B),\ B\subseteq N_D(A)\}.$$

Let $x,y\in X$. A \emph{geodesic segment} joining $x$ to $y$ is an isometric embedding
$\alpha:[a,b]\subseteq \mathbb R\to X$ such that $\alpha(a)=x$ and $\alpha(b)=y$. A metric space $X$ is called a \emph{geodesic metric space} if every pair of points in $X$ can be joined by a geodesic segment. We work throughout with connected graphs, endowed with the path metric in which each edge has length one. In particular, every graph is a geodesic metric space. For a graph $\Gamma$, we denote its vertex and edge sets by $V(\Gamma)$ and $E(\Gamma)$ respectively. Let $X$ and $Y$ be metric spaces.

\begin{enumerate}
\item Let $\lambda\geq1$ and $\epsilon\geq0$. A map $f:X\to Y$ is called a \emph{$(\lambda,\epsilon)$-quasiisometric embedding} if
$\frac{1}{\lambda}d_X(x,x')-\epsilon \leq
d_Y(f(x),f(x')) \leq \lambda d_X(x,x')+\epsilon$ for all $x,x'\in X$. A $(\lambda,\lambda)$-quasiisometric embedding is simply called a \emph{$\lambda$-quasiisometric embedding}. 

The map $f$ is called a \emph{$(\lambda,\epsilon)$-quasiisometry} if it is a $(\lambda,\epsilon)$-quasiisometric embedding and there exists $D\geq0$ such that $N_D(f(X))=Y.$

\item A \emph{$(\lambda,\epsilon)$-quasigeodesic} in a metric space $X$ is a $(\lambda,\epsilon)$-quasiisometric embedding of an interval $I\subseteq\mathbb R$ into $X$. A (quasi)geodesic $\alpha:I\to X$ is called a \emph{(quasi)geodesic ray} if $I=[0,\infty)$ and a \emph{(quasi)geodesic line} if $I=\mathbb R$.
\end{enumerate}

We end this subsection by recording some more notation and conventions. For $p,q,k \in \mathbb R$ we will write $p\simeq_k q$, $p \preceq_k q$ and $p<<_k q$ to mean respectively
$|p-q| \leq k$, $p \leq q+k$ and $p \leq q-k$. We notice that if $p \simeq_k q$ and $q \simeq_k r$ then $p \simeq_{2k}r$. The same is true for $\preceq_k$ and $<<_k$. We will frequently drop the subscripts indicating the additive constant, and simply use the notation $\simeq, \preceq $ and $<<$.
%%%%%%%%%%%%%%%%%%%%%%%%%%%%%%%%%%%%%%%%%%%%%%%%%%%%%%%%%%%%%%%%
 
\subsection{Gromov boundary of a hyperbolic geodesic metric space}
In his seminal work, Gromov \cite{gromov-hypgps} introduced the notion of hyperbolic spaces. For a detailed account of these spaces, one is referred to \cite{bridson-haefliger}. In the same essay, Gromov defined a boundary of a hyperbolic geodesic metric space, which is now known as the Gromov boundary, named after him. 
For a proper hyperbolic geodesic metric space $Z$, the \emph{Gromov boundary} $\partial Z$ of $Z$ is the set of equivalence classes of geodesic rays in $Z$ starting from a base point $z_0$, i.e.
\[
\partial Z:= \{[\gamma] : \gamma\text{ is a geodesic ray in } Z \text{ such that } \gamma(0)=z_0 \},
\]
where two rays are equivalent if their Hausdorff distance is finite. Define $\overline{Z}:=Z\cup\partial Z.$ Then, with a natural topology, $\overline{Z}$ is a compact metrizable space, and $Z$ is an open dense subset of $\overline{Z}.$ Further, Gromov proved that quasiisometric proper hyperbolic spaces have homeomorphic Gromov boundaries. It is well known that the Gromov boundary of a proper hyperbolic space does not depend on the choice of the base point. For details, see \cite[III.H]{bridson-haefliger}.

\subsection{Horoballs and horofunctions}
Let $(Z, d)$ be a hyperbolic space with Gromov boundary $\partial Z$. In \cite{bowditch-relhyp}, Bowditch defined the notions of a horofunction and a horoball around a point of $\partial Z$.

\begin{definition}\cite[p. 29]{bowditch-relhyp}
\begin{enumerate}
    \item For a point $p \in \partial Z$, a {\em horofunction} about $p$ is a function $h:Z \to \mathbb R$ such that if $x,a \in Z$ and $d(a, [x,p)) \simeq_k 0$, then $h(a) \simeq_{k'} h(x)+ d(x,a)$, where $[x,p)$ is a geodesic ray joining $x$ and $p$. Here the constants $k,k'$ depend on the hyperbolicity constant of $Z$.

    \item A {\em horoball} about $p$ is a closed subset $B \subseteq Z$ such that there is a horofunction $h$ about $p$ with $h(x) \succeq_k 0$ for all $x \in B$ and $h(x) \preceq_k 0$ for all $x \in Z \setminus B$, where the constant $k$ depends on the hyperbolicity constant of $Z$.
    \end{enumerate}
\end{definition}

\subsection{Locally compact relatively hyperbolic groups}\label{subsection-rel-hyp-tdrh-1}

The notion of discrete relative hyperbolicity was introduced by Gromov \cite{gromov-hypgps} and was subsequently elaborated by several authors; see \cite{farb-relhyp,bowditch-relhyp,drutu-sapir,osin-book,groves-manning, hru-rel}. For topological groups, Arora--Mart\'{\i}nez-Pedroza \cite{arora-pedroja} adopted an approach based on the definitions of Bowditch \cite{bowditch-relhyp} and Osin \cite{osin-book}. We recall below the definition of relative hyperbolicity for locally compact groups, together with some preliminary facts that will be used later.

Let $G$ be a locally compact group and let $\mathcal H$ be a finite collection of open subgroups of $G$. The pair $(G,\mathcal H)$ is called a \emph{proper pair} if $G$ has a compact open subgroup and no two distinct non-compact subgroups in $\mathcal H$ are conjugate in $G$; see \cite[Definition D]{arora-pedroja}.

\begin{definition}[Cayley--Abels graph relative to $\mathcal H$ \cite{arora-pedroja}]
\label{definition-cayley-abels-graph-with-resepct-to}
Suppose that $(G,\mathcal H)$ is a proper pair and that $G$ acts cocompactly and discretely (pointwise stabilizers of cells are open subgroups) on a connected simplicial graph $X$. We say that $X$ is a \emph{Cayley--Abels graph of $G$ relative to $\mathcal H$} if:
\begin{enumerate}
\item the stabilizer of every edge is compact,
\item the stabilizer of every vertex is either compact or conjugate to a subgroup in $\mathcal H$,
\item every $H\in\mathcal H$ is the stabilizer of some vertex of $X$,
\item if $H\in\mathcal H$ is non-compact, then any two vertices of $X$ with stabilizer $H$ lie in the same $G$-orbit.
\end{enumerate}
\end{definition}

We say that $G$ is \emph{compactly generated relative to $\mathcal H$} if there exists a compact subset $F \subseteq G$ such that
$F \cup \bigcup_{H\in\mathcal H}H$
generates $G$ algebraically. For a proper pair $(G, \mathcal H)$, a relative Cayley--Abels graph exists if and only if $G$ is compactly generated relative to $\mathcal H$ \cite[Theorem F]{arora-pedroja}. A simplicial graph $X$ is called \emph{fine} if, for every pair of vertices $u,v\in V(X)$ and every $n\in\mathbb N$, there are only finitely many embedded paths of length $n$ joining $u$ and $v$. We can now define relative hyperbolicity.

\begin{definition}\label{definition-tdrh-1}\cite{arora-pedroja}
We say that $G$ is \emph{hyperbolic relative to $\mathcal H$} if there exists a Cayley--Abels graph of $G$ relative to $\mathcal H$ that is fine and hyperbolic.
\end{definition}

By \cite[Theorem H]{arora-pedroja}, this definition is independent of the choice of the Cayley--Abels graph of $G$ relative to $\mathcal H$. The following proposition shows that, by removing compact subgroups from the collection of subgroups with respect to which a group $G$ is relatively hyperbolic, we obtain relative hyperbolicity of $G$ with respect to the remaining non-compact subgroups. We denote an arc $\beta$ joining two vertices $u$ and $v$ in a graph $\Gamma$ by a tuple $(x_0,\cdots,x_n)$, where $x_i\in V(\Gamma)$, $x_0=u,x_n=v$ and, for each $i$, $(x_i,x_{i+1})$ denote the edge of $\beta$. 

\begin{proposition}\label{existence of a cayley-abels graph with infinite degree vertices}
    Suppose $G$ is a locally compact group hyperbolic relative to a collection $\mathcal H$ and $X$ is a Cayley-Abels graph of $G$ relative to $\mathcal H$. Let $V_{\infty}(X)$ be the set of vertices of infinite degree in $X$. Then there exists a Cayley-Abels graph of $G$ relative to the collection of non-compact subgroups in $\mathcal H$ with vertex set $V_{\infty}(X)$, which is fine and hyperbolic. In particular, $G$ is hyperbolic relative to the collection of non-compact subgroups in $\mathcal H$.
\end{proposition}
\begin{proof}
    By Lemma 3.7 of \cite{arora-pedroja}, each element of $V_{\infty}(X)$ has a non-compact stabilizer. Since $X/G$ is finite, choose a finite set of orbit representatives $v_1, \cdots, v_k$ of $V(X)$. Since $X$ is connected, for each $i$ there is some $w_i \in V_{\infty}(X)$ such that $d_X(v_i,w_i)$ is finite. Define $r:= \mathrm{max}_{1 \leq i \leq k} d_X(v_i,w_i)$, which is finite. For any $v \in V(X)$, there is some $i \in \{1, \cdots, k\}$ and $g \in G$ such that $v=gv_i$. Also $gw_i \in V_{\infty}(X)$. Then, $d_X(v, V_{\infty}(X)) \leq d_X(v,gw_i)=d_X(v_i,w_i) \leq r$. Therefore $V_{\infty}(X)$ is $r$-dense in $V(X)$. Now set $n=2r+1$. Define a graph $Y$ with $V(Y)= V_{\infty}(X)$ and $u_1, u_2\in V(Y)$ are joined by an edge in $Y$ if there is an arc $\alpha$ in $X$ of length at most $n$ satisfying $\alpha \cap V_{\infty}(X)= \{u_1,u_2\}$. Note that $G$ acts on $Y$ by graph automorphisms. By \cite[Lemma 2.8]{bowditch-relhyp}, $Y$ is connected and by \cite[Lemma 2.7]{bowditch-relhyp}, $Y$ is fine. 
    
    Now we show that $E(Y)/G$ is finite. Since $E(X)/G$ is finite, choose orbit representatives $e_1, \cdots, e_m$ of edges, each with one endpoint in $V_{\infty}(X)$. For each $i$, define $\mathcal E_i:= \{\alpha=(x_0,x_1, \cdots, x_k): 1 \leq k \leq n, (x_0,x_1)=e_i, x_0, x_k \in V_{\infty}(X), x_1, \cdots x_{k-1} \in V(X) \setminus V_{\infty}(X)\}$, where $\alpha$ is an arc in $X$. Then, for each $i$, $\mathcal E_i$ is finite since each vertex in $V(X) \setminus V_{\infty}(X)$ has finite degree. Now, by the construction of $Y$, $E(Y)= \bigcup_{i=1}^m \bigcup_{\alpha \in \mathcal E_i}G.e_{\alpha}$, where $e_\alpha$ is an edge in $Y$ with endpoints same as $\alpha$. Therefore $E(Y)/G$ is finite. 
    
    Since $V(X)/G$ is finite, $V(Y)/G$ is also finite, and hence $Y/G$ is finite. Let $e \in E(Y)$ with endpoints $u_1,u_2$. Then there is an arc in $X$ of length at most $n$ joining them. Since $X$ is fine, there are only finitely many such arcs; denote that collection by $\mathcal E_n(u_1,u_2)$. Let $H= G_{u_1} \cap G_{u_2}$, where $G_{u_i}$ is the stabilizer of $u_i$. Clearly, $H$ acts on $\mathcal E_n(u_1,u_2)$. Choose $\alpha=(u_1=x_0,x_1, \cdots, x_k=u_2) \in \mathcal E_n(u_1,u_2)$. Then, the $H$-orbit $H \alpha$ of $\alpha$ is finite. If $H_{\alpha}$ is the stabilizer of $\alpha$ in $H$, by orbit-stabilizer theorem, $[H:H_{\alpha}]=|H \alpha|$ and hence $[H:H_{\alpha}]$ is finite. Since $H_{\alpha}$ stabilizes the first edge, say $f$, of $\alpha$, $H_{\alpha} \subseteq G_f$. Also, one can check that $H_{\alpha}= \bigcap_{i=0}^k G_{x_i}$ and each $G_{x_i}$ is open by hypothesis, and hence closed. Then $H_{\alpha}$ is closed, and since $G_f$ is compact by hypothesis, $H_{\alpha}$ is compact. Thus, $H$ is also compact and open. Since $H$ has index at most 2 in $G_e$, $G_e$ is compact and open. Finally, one can show that $X$ and $Y$ are quasiisometric, which implies that $Y$ is hyperbolic. Hence, $Y$ is a Cayley-Abels graph of $G$ relative to the collection of non-compact subgroups in $\mathcal H$, which is fine and hyperbolic.
 \end{proof}
%%%%%%%%%%%%%%%%%%%%%%%%%%%%%%%%%%%%%%%%%%%%%%%%%%%%%%%%%%%%%%%%%%%%%%%%%%%%%%%%%%%%%%%%%%%%%%%%%%%%%%%%%%%%%%%%%%%%%%%%%%%%%%%%%%%%%

\subsection{Nerve of a system of quasiconvex sets}
In \cite{gromov-hypgps}, Gromov introduced the notion of quasiconvex subsets of hyperbolic spaces. For a constant $D\geq 0$, a subset $Y$ of a geodesic metric space $X$ is said to be {\em $D$-quasiconvex} if geodesics in $X$ joining a pair of elements of $Y$ lie in $N_D(Y)$. A subset of $X$ is said to be {\em quasiconvex} if it is $D$-quasiconvex for some $D\geq 0$. A collection $\{Y_{\alpha}\}$ of subsets of $X$ is said to be {\em uniformly quasiconvex} if there exists a constant $D\geq 0$ such that each $Y_\alpha$ is $D$-quasiconvex in $X$. Suppose now $Z$ is a proper and hyperbolic metric space, and let $(Q(p))_{p \in \mathcal F}$ be a collection of subsets of $Z$ with indexing set $\mathcal F$.
\begin{definition}\cite[p. 39]{bowditch-relhyp}
\begin{enumerate}
    \item For a constant $r\geq 0$, the collection $(Q(p))_{p \in \mathcal F}$ is said to be {\em $r$-separated} if $d(Q(p),Q(q)) \geq r$ for $p\neq q \in \mathcal F$. It is said to be {\em sufficiently separated} if it is $r$-separated for some $r>>0$ (i.e., $r>c$, where $c$ is some multiple of the hyperbolicity constant of $Z$). 
    
   \item It is said to be {\em $t$-dense} if $Z=N(\bigcup_{p \in \mathcal F}Q(p),t)$. It is said to be {\em quasidense} if it is $t$-dense for some $t \geq 0$.
    
    \item It is said to be {\em locally finite} if $\{p \in \mathcal F: d(x,Q(p)) \leq u\}$ is finite for all $x \in Z$ and $u \geq 0$. 
    \end{enumerate}
\end{definition}
Suppose that $(Q(p))_{p \in \mathcal F}$ is a sufficiently separated quasidense system of uniformly quasiconvex subsets of $Z$, i.e. it is $r$-separated and $t$-dense for some $r>>0,t > 0$. A short argument shows that this forces $t \geq r/2$. Let $u$ be a constant greater than $2t$. One can construct a graph, $\mathcal L$, with vertex set $\mathcal F$, where two vertices $p,q \in \mathcal F$ are adjacent whenever $d(Q(p),Q(q)) \leq u$. Bowditch showed that $\mathcal L$ is connected \cite[p. 43]{bowditch-relhyp} and called it as {\em $u$-nerve} of $(Q(p))_{p \in \mathcal F}$. The graph $\mathcal L$ is said to be a {\em nerve} for $(Q(p))_{p \in \mathcal F}$ if it contains the $u_1$-nerve and is contained in the $u_2$-nerve, for two constants $u_1$ and $u_2$ with $u_2 \geq u_1 > 2t$.
\begin{proposition}\cite[Proposition 7.8]{bowditch-relhyp}\label{nerve is fine and hyp}
    Suppose that $(Q(p))_{p \in \mathcal F}$ is a locally finite quasidense sufficiently separated system of uniformly quasiconvex subsets of $Z$. Then any nerve for $(Q(p))_{p \in \mathcal F}$ is fine and hyperbolic.
\end{proposition}
%%%%%%%%%%%%%%%%%%%%%%%%%%%%%%%%%%%%%%%%%%%%%%%%%%%%%%%%%%%%%%%%%%%%%%%%%%%%%%%%%%%%%%%%%%%%%%%%%%%%%%%%%%%%%%%%%%%%%%%%%%%%%%%%%%
\subsection{Crossratios, system of annuli and quasimetric}
We begin this subsection by recalling the notion of crossratios on a set introduced by Bowditch in \cite{bowditch-jams}. 
\begin{definition}\cite[p. 646]{bowditch-jams}
\begin{enumerate}
    \item Let $S$ be a set. A {\em crossratio} on $S$ is a map $(..|..)$ from the set of distinct ordered $4$-tuples of elements of $S$ to $[0, \infty)$ which satisfies the symmetry condition $(xy|zw)=(yx|zw)=(zw|xy)$ for all distinct $x,y,z,w \in S$.

    \item $(..|..)$ is said to be a {\em $k$-hyperbolic crossratio} if it satisfies the following:
    \begin{enumerate}
        \item[{$(C1)$}] for any distinct $x,y,z,w \in S$, there is a permutation of $\{x,y,z,w\}$ such that $(xy|zw) \simeq_k 0$ and $(xz|yw) \simeq_k 0$,
        \item[{$(C2)$}] for any distinct $x,y,z,w,u \in S$, there is a permutation of $\{x,y,z,w,u\}$ such that $(xy|zu)\simeq_k (xy|wu);
(xu|zw)\simeq_k (yu|zw); (xy|zw) \simeq_k (xy|zu)+(xu|zw)$;
and $(ab|cd) \simeq_k 0$ for all other possibilities where $a,b,c,d \in \{x,y,z,w,u\}$ are distinct.
    \end{enumerate}
     $(..|..)$ is said to be {\em hyperbolic} if it is $k$-hyperbolic for some $k$.
\end{enumerate}
\end{definition}
\textbf{Some notations:} For any $x,y,z,w,u \in S$ and $k \in \mathbb R$ we use the following notations:

$(xy : zw)_k$ denotes $(xz| yw) \simeq_k 0$ and $(xw|yz) \simeq_k 0$;

$(xy : u : zw)_k$ denotes $(xu : zw)_k; (xy : zw)_k;(uy : zw)_k; (xy : uw)_k$ and $(xy : zu)_k$; 

Generally, the additive constant $k$ is taken to be equal to the constant of hyperbolicity of the crossratio. Thus we will frequently omit the subscript $k$.

\begin{definition}\cite[p. 649]{bowditch-jams}
    A hyperbolic crossratio is said to be a {\em path crossratio} if for any distinct $x,y,z,w \in S$ and for any $p \leq (xy|zw)$, there exists $u \in M$ such that $(xy:u:zw)$ and $(xy|zu) \simeq p$.
\end{definition}
Now we recall the notion of a system of annuli on a compact Hausdorff topological space and related results given by Bowditch \cite{bowditch-jams} and Yaman \cite{yaman-relhyp}.  Let $X$ be a metrizable compact Hausdorff topological space and let $d$ be any metric on $X$ inducing the topology on $X$. 

\begin{definition}\cite[p. 657]{bowditch-jams}
    An {\em annulus} $A$ is defined to be an ordered pair $(A^-, A^+)$ of disjoint closed subsets of $X$ such that $X \setminus(A^- \cup A^+) \neq \varnothing$. A system of annuli $\mathcal A$ is a set of such annuli.
\end{definition}

For an annulus $A=(A^-, A^+)$, write $-A=(A^+, A^-)$. A system of annuli $\mathcal A$ is said to be {\em symmetric} if for any $A \in \mathcal A$, $-A \in \mathcal A$.  We write $\lambda (A)= \text{min}\{\text{diam}(A^-), \text{diam}(A^+)\}$  and $\mu(A)= d(A^-,A^+)$. 

Let $K$ be a closed set in $X$ and $A$ be an annulus. Write $K<A$ if $K \subseteq \mathrm{int} A^-$ and $K>A$ if $K \subseteq \mathrm{int} A^+$. For any two annuli $A,B$, we write $A < B$ if $X= \mathrm{int} A^+ \cup \mathrm{int} B^-$. It is easy to verify that $A<B$ implies $-B<-A$ and that $A<B<C$ implies $A<C$. Let $\mathcal A$ be a system of annuli and $K, L$ be closed subsets of $X$. Define $(K|L) \in \mathbb N \cup \{\infty\}$ to be the maximum number $n$ such that there are nested annuli $A_1,\cdots,A_n$ separating $K$ and $L$, i.e., $K<A_1<\cdots <A_n<L$. If there is no such maximum, then $(K|L)$ is taken to be $\infty$. If $K=\{x_1,\cdots,x_n\}$, $(\{x_1,\cdots,x_n\}|L)$ is abbreviated as $(x_1,\cdots,x_n|L)$. In particular, $(\{x,y\}|\{z,w\})=(xy|zw)$ for any $x,y,z,w \in X$. Then the map $(..|..):\Theta_4(X) \to [0, \infty)$ defines a crossratio on $X$.

 \begin{proposition}\cite[Proposition 6.5]{bowditch-jams}
     Let $\mathcal A$ be a symmetric annulus system defined on $X$ satisfying the following conditions:
     \begin{enumerate}
         \item[{$(A1)$}] there does not exist any set of four distinct points $x,y,z,w \in X$ such that $(xz|yw)>0$ and $(xw|yz)>0$,
         \item[{$(A2)$}] if $x \neq y$ and $z \neq w$ in $X$, then $(xy|zw)< \infty$.
     \end{enumerate}
     Then the map $(..|..)$ defined as above is a hyperbolic path crossratio on $X$.
 \end{proposition}
  Let $\mathcal A$ be a symmetric annulus system defined on $X$. The following property is denoted by $(A3)$ \cite[p.48]{yaman-relhyp}:

 $(A3)$ For every $x,y,z \in X$ such that $x \notin \{y,z\}$ there exists a neighborhood $N_{x}^{yz}$ of $x$ such that for all $w \in N_{x}^{yz}$ we have $(xw:yz)$.

\begin{definition}\cite[p. 50]{yaman-relhyp}
    A point $x \in X$ is said to be a {\em conical point} if $(x|ab)= \infty$ for any two distinct points $a,b \in X$.
\end{definition}
We denote the set of conical points by $\Xi$. Now we recall the definition of a quasimetric.

\begin{definition}\cite[p. 649]{bowditch-jams}
    A {\em $k$-quasimetric} $\rho$ on a set $Q$ is a map from $Q^2$ to $[0,\infty)$ which satisfies the following:
    \begin{enumerate}
        \item $\rho(x,x)=0$ for all $x \in Q$,
        \item $\rho(x,y)=\rho(y,x)$ for all $x,y \in Q$,
        \item $\rho(x,z) \leq \rho(x,y)+ \rho(y,z)+k$ for all $x,y,z \in Q$.
    \end{enumerate}
    $\rho$ is said to be a {\em quasimetric} if it is a $k$-quasimetric for some $k$.
\end{definition}
Let $(Q, \rho)$ be a $k$-quasimetric space. We can define a crossratio $(..|..)_{\rho}$ on $Q$, known as the {\em induced crossratio}, by
$$(xy|zw)_{\rho}= \frac{1}{2}\{\text{max}\{\rho(x,y)+ \rho(z,w), \rho(x,z)+ \rho(y,w), \rho(x,w)+ \rho(y,z)\}-(\rho(x,y)+ \rho(z,w))\}.$$

\begin{definition}\cite[Page 650]{bowditch-jams}
    $(1)$ A quasimetric space is said to be {\em hyperbolic} if there exists a $k$ such that the induced crossratio defined above satisfies $(C1)$ for the constant $k$. The constant $k$ is referred to as the {\em constant of hyperbolicity}.

    $(2)$ A {\em $k$-geodesic segment} is a finite sequence of points $\{x_i\}_{\{i=0,\cdots,n\}}$
satisfying $\rho(x_i,x_j) \simeq_k |i-j|$ for all $i,j \in \{0,\cdots,n\}$. A quasimetric is said to be a {\em path quasimetric} if there is a $k \geq 0$ such that every two points can be connected by a $k$-geodesic segment.
\end{definition}
%%%%%%%%%%%%%%%%%%%%%%%%%%%%%%%%%%%%%%%%%%%%%%%%%%%%%%%%%%%%%%%%%%%%%
\section{Locally compact convergence groups}\label{section 3}
The notion of a convergence group was introduced by Gehring and Martin \cite{gehring-martin} to describe the dynamical properties of Kleinian groups acting on the ideal
sphere of (real) hyperbolic space. Later, this notion was generalized to groups acting on compact Hausdorff spaces by several authors including Tukia \cite{tukia}, Freden \cite{freden}, and Bowditch \cite{bowditch-cgnce}. 
The goal of this section is to recall some notions and results concerning locally compact convergence groups, and include several additional results that will be useful in the subsequent sections.
For a Hausdorff space $M$, let $M^3$ be the space of ordered triples with the product topology. We denote by $\Theta_3(M)$ the set of distinct ordered triples of $M$ with the subspace topology from $M^3$.
We begin by recalling a few notions of locally compact groups acting on compact Hausdorff spaces, introduced by Carette and Dreesen in \cite{mathieu-dennis-locally-compact-convergence}. {\em Throughout this section, the group $G$ denotes a locally compact topological group.}

\begin{definition}
Let $G$ be a group acting on a compact Hausdorff topological space $M$.
\begin{enumerate}
  \item \cite[Definition 11]{mathieu-dennis-locally-compact-convergence}
         A sequence $\{g_n\}_n$ of elements of $G$ is said to be a {\em collapsing sequence} if there are points $a,b \in M$ such that $g_n|_{M \setminus \{a\}}$ converges locally uniformly to the point $b$.

\item \cite[p. 807]{mathieu-dennis-locally-compact-convergence}
  The group $G$ is said to be a {\em convergence group} if the induced action of $G$ on $\Theta_3(M)$ is proper. 
\end{enumerate}
\end{definition}

The following lemma shows that if a sequence $\{g_n\}_n$ converges locally uniformly to $b$ on $M\setminus\{a\}$ then $\{g_n^{-1}\}_n$ converges locally uniformly to $a$ on $M\setminus\{b\}$.
\begin{lemma}\label{inverse seq}
  Let $G$ be a group acting as a convergence group on a compact Hausdorff space $M$. If, for a sequence $\{g_n\}_n$ in $G$, there exist $a,b \in M$ such that $g_n|_{M \setminus \{a\}} \to b$ locally uniformly, then $g_n^{-1}|_{M \setminus \{b\}} \to a$ locally uniformly.
\end{lemma}
\begin{proof}
    Let $L$ be a compact subset of $M \setminus \{b\}$ and $V$ be a neighborhood of $a$ in $M$. Therefore, $M \setminus L$ is a neighborhood of $b$ in $M$ and $M \setminus V$ is a compact subset of $M \setminus \{a\}$. Then, by the given condition, $g_n(M \setminus V) \subseteq M \setminus L$ for all sufficiently large $n$. This implies that $M \setminus V \subseteq g_n^{-1}(M \setminus L) \subseteq M \setminus g_n^{-1}L$ for all sufficiently large $n$. Hence, $g_n^{-1}L \subseteq V$ for all sufficiently large $n$ and we are done.
\end{proof}

Now we generalize the notion of a collapsing set for a locally compact group.
\begin{definition}[Collapsing set]
    Let $G$ be a group acting on a compact Hausdorff space $M$. A subset $S$ of $G$ is said to be a {\em collapsing set with respect to the pair $(a,b)$} if for all compact subsets $K \subseteq M \setminus \{a\}$ and $L \subseteq M \setminus \{b\}$, the set $\{g \in S: gK \cap L \neq \varnothing\}$ is relatively compact. The subset $S$ is said to be a {\em collapsing set} if it is a collapsing set with respect to some pair $(a,b)$.
    \end{definition}

The following proposition shows that the three different notions of locally compact convergence groups are equivalent. This is a generalization of the corresponding result proved by Bowditch in \cite{bowditch-cgnce}. Since not every sequence of distinct elements of $G$ is wandering, the proof is not a straightforward generalization of Bowditch's result. Most of the time, we use the second characterization of the following proposition for convergence groups.

\begin{proposition}\label{convergence action}
   For a group $G$ acting on a compact Hausdorff topological space $M$, the following are equivalent.
   \begin{enumerate}
       \item Every infinite subset of $G$ has a collapsing subset.
       \item Every wandering sequence in $G$ has a collapsing subsequence.
       \item The action of $G$ on $\Theta_3(M)$ is proper.
   \end{enumerate}
\end{proposition}
\begin{proof}
    (1) $\iff$ (2): Suppose every infinite subset of $G$ has a collapsing subset. Let $\{g_n\}_n$ be a wandering sequence in $G$. Then $\{g_n:n \in \mathbb N\}$ is an infinite subset of $G$. Therefore, it has a collapsing subset, say $S$. This means that there exist $a,b \in M$ such that for all compact subsets $K \subseteq M \setminus \{a\}$ and $L \subseteq M \setminus \{b\}$, the set $\{g_n \in S:g_nK \cap L \neq \varnothing\}$ is relatively compact. Therefore, for all compact subsets $K \subseteq M \setminus \{a\}$ and any neighborhood $U$ of $b$, $g_nK \cap (M \setminus U)= \varnothing$ for all sufficiently large $n$, since $\{g_n\}_n$ is wandering. Hence,  $g_nK \subseteq U \neq \varnothing$ for all sufficiently large $n$. This implies we can choose a subsequence $\{g_{n_k}\}_k$ of $\{g_n\}_n$ from $S$ such that $g_{n_k}|_{M \setminus \{a\}} \to b$ locally uniformly. Hence, $\{g_n\}_n$ has a collapsing subsequence.

    Conversely, suppose every wandering sequence in $G$ has a collapsing subsequence. Let $S$ be an infinite subset of $G$. Then we have the following two cases:

    \textbf{Case 1:} There does not exist any wandering sequence in $S$.

    Then any sequence in $S$ lies in some compact set. Therefore for any $a,b \in M$ and for all compact sets $K \subseteq M \setminus \{a\}, L \subseteq M \setminus \{b\}$, $\{g_n \in S: g_nK \cap L \neq \varnothing\}$ lies in a compact set for any sequence $\{g_n\}_n$ in $S$. Therefore $\{g_n \in S: g_nK \cap L \neq \varnothing\}$ is relatively compact for any sequence $\{g_n\}_n$ in $S$, and hence $S$ has a collapsing subset.

    \textbf{Case 2:} There exists a wandering sequence $\{g_n\}_n$ in $S$.

    Then it has a collapsing subsequence $\{g_{n_k}\}_k$, which implies that there exist $a,b \in M$ such that $g_{n_k}|_{M \setminus \{a\}} \to b$ locally uniformly. Let $K$ be a compact subset of $M \setminus \{a\}$ and $L$ be a compact subset of $M \setminus \{b\}$. Therefore, $g_{n_k}K \subseteq (M \setminus L)$ for all sufficiently large $k$. Then $\{g_{n_k}: g_{n_k}K \cap L \neq \varnothing\}$ is a finite set, hence $S$ has a collapsing subset.

    (2) $\iff$ (3): See Proposition 2 in \cite{mathieu-dennis-locally-compact-convergence}.
    \end{proof}

\begin{definition}\cite[Definition 13]{mathieu-dennis-locally-compact-convergence}
     \label{defn:conical-limit-point-1}Let $G$ be a group acting as a convergence group on a compact metrizable space $M$. A point $x\in M$ is said to be {\em conical} if there are $b \neq c \in M$ and a sequence $\{g_n\}_n$ in $G$ such that $g_n|_{M \setminus \{x\}} \to c$ locally uniformly and $g_nx \to b$. 
\end{definition}
\begin{lemma}\label{seq. corresponding to a conical limit point is wandering}
    The sequence $\{g_n\}_n$ as in Definition \ref{defn:conical-limit-point-1} is wandering.
\end{lemma}
\begin{proof}
    Let, if possible, $\{g_n\}_n$ is not wandering. Then, there exists a compact subset $F\subset G$ such that $g_n \in F$ for all sufficiently large $n$. Therefore, there exists a convergent subsequence $\{g_{n_k}\}_k$ of $\{g_n\}_n$ converging to some $g \in F$. Now, for any $y \neq x$ in $M$, $g_{n_k}y \to gy$. This implies $gy=c$ for any $y \neq x$. This is a contradiction since $G$ acts on $M$ by homeomorphisms. Hence $\{g_n\}_n$ is wandering.
\end{proof}
\begin{definition}\label{defn:conical-limit-point-2}
    Let $G$ be a locally compact group acting by isometries on a proper hyperbolic space $(Z,d)$. A point $\zeta \in \partial Z$ is said to be a conical limit point if there exists a sequence $\{g_n\}_n$ in $G$ such that for some (any) $x \in Z$ and some (any) geodesic ray $c$ in $Z$ tending to $\zeta$, we have $g_nx \to \zeta$ and the distances $d(g_nx,c)$ are uniformly bounded.
\end{definition}
The proof of the proposition follows from the proof of \cite[Proposition 1.2]{bowditch-cgnce} (see also \cite[Proposition 2.23]{combinationlocallyquasiconvexhyperbolic}).

\begin{proposition}\label{convergence action on bdry}
    If a locally compact group $G$ acts properly by isometries on a proper hyperbolic space $Z$, then, with respect to the induced action, $G$ acts on $\partial Z$ as a convergence group.
\end{proposition}

\begin{proposition}\label{proposition:both-defn-of-conical-are-equi}
    For the action of $G$ on $\partial Z$, Definition \ref{defn:conical-limit-point-1} and \ref{defn:conical-limit-point-2} are equivalent.
\end{proposition}
\begin{proof}
    Let $\zeta$ be a conical limit point of $\partial Z$ in the sense of Definition \ref{defn:conical-limit-point-2}.  Then there exists a sequence $\{g_n\}_n$ in $G$ such that for some (any) $x \in Z$ and some (any) geodesic ray $c$ in $Z$ tending to $\zeta$, we have $g_nx \to \zeta$ and the distances $d(g_n^{-1}x,c)$ are uniformly bounded. Since $g_nx \to \zeta$, for any $R\geq 0$, there exists $N \in \mathbb N$ such that $d(x, g_nx) > R$ for all $n \geq N$. Let $F$ be a compact set in $G$. Since the map $g \mapsto d(x,gx)$ is continuous, it is uniformly bounded on $F$. Thus, $g_n \notin F$ for all sufficiently large $n$ and hence $\{g_n\}_n$ is wandering. The rest of the proof follows using the arguments of the proof of \cite[Proposition A.2.]{hruska-healy}.
\end{proof}

Suppose that $G$ acts as a convergence group on a compact metrizable space $M$ with $|M| \geq 3$. For $g \in G$, fix $g := \{x \in M: gx= x\}$. We recall the following definition given by Carette and Dreesen in \cite{mathieu-dennis-locally-compact-convergence}.

\begin{definition}\cite[p. 820]{mathieu-dennis-locally-compact-convergence}
    An element $g$ in $G$ is {\em elliptic} if $\langle g \rangle$ is relatively compact. Suppose $\langle g \rangle$ is not relatively compact. Then, $g$ is said to be {\em parabolic} (resp. {\em loxodromic}) if $|\text{fix } g | = 1$ (resp. $|\text{fix  }g | = 2$).
\end{definition}

In the case of discrete convergence groups, these three possibilities are mutually exclusive. This was shown by Tukia and Bowditch, in \cite{tukia} and \cite{bowditch-cgnce} respectively. We show a similar result for locally compact convergence groups.

\begin{lemma}\label{mutually exclusive}
    Every element of $G$ is elliptic, parabolic, or loxodromic.
\end{lemma}
\begin{proof}
    Let $g \in G$. If $\langle g \rangle$ is relatively compact, then $g$ is elliptic. Assume that $\langle g \rangle$ is not relatively compact. Suppose $|\text{fix }g| >2$, and let $x,y,z$ be three distinct elements in \text{fix }$g$. Therefore $g^n$ fixes $T=\{x,y,z\}$ for all $n \in \mathbb Z$. Hence $g^nT \cap T \neq \varnothing$ for all $n \in \mathbb Z$, and $g^n$ lies in a compact set for all $n \in \mathbb Z$ as $G$ acts properly on $\Theta_3(M)$. Then $\langle g \rangle$ is relatively compact, a contradiction. Therefore $|\text{fix }g| \leq 2$. Then it suffices to show that $\text{fix }g \neq \varnothing$. Since $\langle g \rangle$ is not relatively compact, by Lemma \ref{Non-compact subgroup contains wandering seq}, $\langle g\rangle$ contains a wandering sequence, say $\{g^{n_k}\}_k$. By the convergence property, up to passing to a subsequence, there exist $a,b \in M$ such that $g^{n_k}|_{M\setminus\{a\}} \to b$ locally uniformly. Now choose any $c \in M \setminus \{a,g^{-1}a\}$. Therefore $g^{n_k}c \to b$, and $g^{n_k+1}c= gg^{n_k}c\to gb$. But also $g^{n_k+1}c= g^{n_k}gc\to b$, since $gc \neq a$. Hence, $gb=b$ and $\text{fix }g \neq \varnothing$.
\end{proof}

\begin{lemma}\label{conjugate}
    A conjugate of a parabolic element is parabolic, and a conjugate of a loxodromic element is loxodromic.
\end{lemma}
\begin{proof}
    Let $g$ be a parabolic or loxodromic element of $G$ and $hgh^{-1}$ be a conjugate of $g$ for some $h \in G$. Let, if possible, $\overline{\langle hgh^{-1} \rangle}$ be compact. Then $\langle g \rangle \subseteq h^{-1}\overline{\langle hgh^{-1} \rangle}h$, hence $\overline{\langle g \rangle}$ is compact, a contradiction. Therefore, $\overline{\langle hgh^{-1} \rangle}$ is not compact.

    If $g$ is parabolic, it has a unique fixed point $p\in M$. Hence $hp$ is a fixed point of $hgh^{-1}$. Suppose $hgh^{-1}(q)=q$ for some $q \neq hp$. Therefore, $h^{-1}q$ is a fixed point of $g$, a contradiction. Therefore $hgh^{-1}$ has a unique fixed point $hp$, hence parabolic. If $g$ is loxodromic with fix $g=\{p,q\}$. Then, fix $hgh^{-1}=\{hp,hq\}$, hence $hgh^{-1}$ is loxodromic.
\end{proof}

One can see that the definition of geometrical finiteness for a discrete convergence group is a natural generalization of the Beardon--Maskit definition for Kleinian groups acting on the unit sphere of $\mathbb R^3$ in \cite{beardon1974limit}. There are several equivalent definitions of geometrical finiteness for a 3-dimensional Kleinian group, which are given and used by \cite{ahlfors1966fundamental}, \cite{greenberg1966fundamental}, \cite{bers1970boundaries}, \cite{marden1974geometry}, \cite{thurstonnotes}. The generalization of these definitions and their equivalence for Kleinian groups in all dimensions was given by Bowditch in \cite{bowditch1993geometrical}. He also gave the generalization for groups acting on a complete simply connected Riemannian manifold of pinched negative curvature in \cite{bowditch1995geometrical}. The notion of geometrical finiteness has been extended to discrete convergence groups by Tukia in \cite{tukiaconical}. We now introduce the notion of a geometrically finite locally compact convergence group in a similar way as in the discrete setting. We start by defining a bounded parabolic point for a locally compact convergence group.

\begin{definition}
    Let $G$ be a group acting as a convergence group on a compact Hausdorff topological space $M$. We say that a subgroup $H \leq G$ is {\em parabolic} if it is not relatively compact, fixes some point of $M$, and contains no loxodromic element. 
\end{definition}

\begin{lemma}\label{lemma:fixed-point-is-unique}
    A fixed point of a parabolic subgroup is unique.
\end{lemma}
\begin{proof}
    Let $H$ be a parabolic subgroup and let, if possible, $H$ have two fixed points $p \neq q$. Since $H$ is not relatively compact, we can find a wandering sequence $\{h_n\}_n$ in $H$ by Lemma \ref{Non-compact subgroup contains wandering seq}. By the convergence property, up to passing to a subsequence, there exist $a,b \in M$ such that $h_n|_{M \setminus \{a\}} \to b$ locally uniformly. By Lemma \ref{inverse seq}, $h_n^{-1}|_{M \setminus \{b\}} \to a$ locally uniformly. Also, $h_np=p$ and $h_nq=q$ for all $n$. If $p \neq a$, then $h_np \to b$, which implies $p=b$. In this case, $q \neq b$. Then $h_n^{-1}q \to a$, which implies $a=q$. If $p=a$, then $q \neq a$. Therefore $h_nq \to b$, which implies $b=q$. Hence $(a,b)=(p,q)$ or $(q,p)$ and thus $a \neq b$. By \cite[Lemma 20]{mathieu-dennis-locally-compact-convergence}, $h_n$ is loxodromic for every $n$, a contradiction. Hence, the lemma.
\end{proof}

For discrete convergence groups, the stabilizer of a parabolic point does not contain a loxodromic element. This need not be true for locally compact groups. For example, for the action of the isometry group of the upper half-plane $\mathbb H^2$ on $\mathbb R\cup \{\infty\}$, the point $\infty$ is a parabolic point. It can also be seen that it is conical (see \cite[Section 6]{mathieu-dennis-locally-compact-convergence}). However, its stabilizer contains loxodromic elements. Thus, we need to modify the definition of a maximal parabolic subgroup. 

\begin{definition}
    \begin{enumerate}
        \item The unique fixed point of a parabolic subgroup is called a {\em parabolic point}. The $G$-stabilizer of a parabolic point is called a {\em maximal parabolic subgroup} of $G$ provided it does not contain a loxodromic element. A parabolic point $x$ is said to be a {\em bounded parabolic point} if $(M\setminus \{x\}) / Stab_G(x)$ is compact. 
        \item A convergence group, $G$, acting on a compact Hausdorff topological space $M$, is said to be \em{geometrically finite} if every point of $M$ is either a conical limit point or a bounded parabolic point.
     \end{enumerate}
\end{definition}

Throughout the paper, for a space $X$ admitting a convergence group action, we denote the set of bounded parabolic points by $X_{bp}$.

\begin{proposition}\label{proposition:bounded-parabolic-is-not-conical}
    Let $G$ be a locally compact group acting as a convergence group on a compact Hausdorff space $M$, where $|M| \geq 3$. Suppose that $p \in M$ is a bounded parabolic point of $M$. Then $p$ is not a conical limit point.
\end{proposition}
\begin{proof}
Let, if possible, $p$ be a conical limit point. Then, there is a sequence $\{g_n\}_n$ in $G$ and $a \neq b \in M$ such that $g_np \to a$ and $g_nx \to b$ for any $p \neq x\in M$. Let $H:= Stab_{G}(p)$. Since $H$ acts cocompactly on $M \setminus \{p\}$, there is a compact subset $K \subseteq M \setminus \{p\}$ such that $HK= M \setminus \{p\}$. Let $c \in M \setminus \{a\}$. Since $g_np \to a$, for sufficiently large $n$, $g_n^{-1}c \neq p$. We can choose $h_n \in H$ such that $h_ng_n^{-1}c \in K$. Define $k_n:= g_nh_ng_n^{-1}$. Now $k_n(g_np)= g_nh_np= g_np \to a$ and since $h_ng_n^{-1}c \in K$, $k_nc= g_n(h_ng_n^{-1}c) \to b$. We claim that $\{k_n\}_n$ has a convergent subsequence in $G$. Suppose otherwise. Then it is wandering and, by the convergence property, up to passing to a subsequence, there exist $u,v \in M$ such that $k_n|_{M \setminus \{u\}} \to v$. Since each $k_n$ is conjugate to an element of $H$, it is not loxodromic by Lemma \ref{conjugate}. Therefore, by \cite[Lemma 20]{mathieu-dennis-locally-compact-convergence}, $u=v$. Suppose $u \neq a$. Since $g_np \to a$, $k_n(g_np) \to u$. As noted above $k_n(g_np) \to a$, we get a contradiction. Therefore $u=a$ and $k_n|_{M \setminus \{a\}} \to a$. Since $c \neq a$, $k_nc \to a$. Also, $k_nc \to b$, which contradicts the fact that $a \neq b$. Hence the claim.

Up to passing to a subsequence, suppose $k_n \to k$ for some $k \in G$. Since $g_np \to a$, by continuity of the action, $k_n(g_np) \to ka$ and hence $ka=a$. Since $k_nc \to b$, $kc=b$. Thus, for any $c \in M \setminus \{a\}$, there exists $k \in Stab_G(a)$ such that $kc=b$. 

We now show that $G$ has no global fixed point. Suppose $G$ fixes $z$ for some $z \in M$. If $z \neq p$, $H \subset Stab_G(z)=G$ and hence $H= H \cap Stab_G(z)$, which is compact by the properness of the action of $H$ on $M \setminus \{p\}$. This is a contradiction, since $H$ is not relatively compact. Thus, $z=p$ and $g_np=p$ for all $n$. Hence, $p=a$ and $g_nq \to b \neq p$ for every $q \neq p$. By Lemma \ref{seq. corresponding to a conical limit point is wandering}, $\{g_n\}_n$ is wandering, which contradicts the properness of the action of $H$ on $M \setminus \{p\}$. Therefore, there is no such $z$. Then, there is some $g \in G$ such that $ga \neq a$. Then, by the above paragraph, there exists $h \in Stab_G(a)$ such that $h(ga)=b$ and for any $x \neq a$, there exists $h' \in Stab_G(a)$ such that $h'x=b$. Hence $h'^{-1}hga=x$ and therefore $Ga=M$. Then, it follows that the action of $G$ on $M$ is transitive. By \cite[Lemma 21]{mathieu-dennis-locally-compact-convergence}, $G$ contains a loxodromic element $g'$. Let $w$ be a fixed point of $g'$. Then there exists some $f \in G$ such that $fw=p$. Therefore, $fg'f^{-1}(p)=p$ and hence $fg'f^{-1} \in Stab_G(p)$. But $g'$ is loxodromic, hence $fg'f^{-1}$ is loxodromic by Lemma \ref{conjugate}, a contradiction. Hence $p$ is not a conical limit point.
\end{proof}
\textbf{Proof of Theorem \ref{theorem:maximal-parabolic-open-compactly-generated}:}
    Let $d$ be the metric on $M$. Let $F$ be a symmetric, compact generating set of $G$ that contains a neighborhood of the identity element $1$ of $G$. Since $p$ is bounded parabolic, there exists a compact subset $K \subseteq M \setminus \{p\}$ such that $HK= M \setminus \{p\}$ where $H:= Stab_G(p)$. Define $A:= \{g \in G: gp \in K\} \cup \{1\}$. First we observe that $G=HA$. Indeed, if $g \in H$, then $g=g1 \in HA$. If $g\in G\setminus H$, then $gp \neq p$ and thus there are $h \in H, k \in K$ such that $gp=hk$. This implies that $h^{-1}gp \in K$. Therefore $h^{-1}g \in A$ and $g \in HA$. 
    
{\em $H$ is compactly generated.} Fix three distinct elements $x,y,z$ in $M$. We show that there exists a neighborhood $U$ of $p$ such that, for every $g \in AF$, at least two of $gx,gy,gz$ lie outside $U$. Suppose this is not true. Then, without loss of generality, there are sequences $\{a_n\}_n$ in $A$ and $\{s_n\}_n$ in $F$ such that $a_ns_nx \to p$ and $a_ns_ny \to p$. We next note that $\{a_n\}_n$ is wandering. For, if $a_n$ lies in a compact subset $C$ of $G$, then compactness of $CF$ implies that $\mathrm{inf}_{g \in CF}d(gx,gy) > 0$, since $x \neq y$. Therefore $d(a_ns_nx, a_ns_ny) > 0$, a contradiction and thus $\{a_n\}_n$ is wandering. By the convergence property, up to passing to a subsequence, there exist $u,v \in M$ such that $a_n|_{M \setminus \{u\}} \to v$ locally uniformly. Since $a_n \in A$, $a_np \in K$. Since $K$ is compact, up to passing to a subsequence, $a_np \to w$ for some $w \in K$. We now show that $v= w$. If $p \neq u$, then $a_np \to v$ and thus $v=w$. If $p=u$ and $v\neq w$, then $a_np \to w$ and $a_nx \to v$ for every $x \neq u=p$. This implies that $p$ is a conical limit point, a contradiction by Proposition \ref{proposition:bounded-parabolic-is-not-conical}. Hence $v=w \in K \subseteq M \setminus \{p\}$. Now, since $F$ is compact, up to passing to a subsequence, $s_nx \to x'$ and $s_ny \to y'$ such that $x' \neq y'$. At least one of $x',y'$ is different from $u$. Suppose $x' \neq u$. Then, using uniform convergence  of $\{a_n\}$ on compact subsets of $M\setminus\{u\}$, $a_ns_nx \to v \neq p$, a contradiction.

Consider the continuous orbit map $\phi_p:G \to M$ given by $\phi_p(g)= gp$. Then $H= \phi_p^{-1}\{p\}$ and hence $H$ is closed. Define $T:= \{h \in H: hAF \cap A \neq \varnothing\}$. First, we show that $T$ is relatively compact in $H$. Suppose not. Since $H$ is closed in $G$, $T$ is not relatively compact in $G$. Then, by Lemma \ref{Non-compact subgroup contains wandering seq}, $T$ contains a sequence $\{h_n\}_n$ which is wandering in $G$ as well as in $H$. Since $H$ contains no loxodromic element, up to passing to a subsequence, $h_n|_{M \setminus \{p\}} \to p$ locally uniformly. Now by the definition of $T$, there exist $a_n,b_n \in A$ and $s_n \in F$ such that $h_na_ns_n=b_n$. By the above paragraph, we choose a neighborhood $U$ of $p$ such that at least two of $a_ns_nx, a_ns_ny, a_ns_nz$ lie outside $U$. Up to passing to a subsequence, we may assume that these are $a_ns_nx$ and $a_ns_ny$. Since $M \setminus U$ is a compact subset of $M \setminus \{p\}$, $h_na_ns_nx \to p$ and $h_na_ns_ny \to p$. Thus, $b_nx \to p$ and $b_ny \to p$. However, $b_n \in A \subseteq AF$, which gives a contradiction to the choice of $U$. Thus, $T$ is relatively compact and therefore $\overline T$ is compact. We now show that $H=\langle \overline T \rangle$. Clearly, $\langle \overline T \rangle\subseteq H$. Let $h \in H$. Then $h=s_1 \cdots s_m$, where $s_i \in F$. Since $G=HA$, for each $1\leq i\leq m$, $s_1\cdots s_i=h_ia_i$, where $h_i \in H$ and $a_i \in A$. We choose $h_0=a_0=1, h_m=h, a_m=1$. Note that $h_{i-1}a_{i-1}s_i= h_ia_i$, which implies $h_i^{-1}h_{i-1}a_{i-1}s_i=a_i$. Therefore $h_i^{-1}h_{i-1} \in T$. Then $h= \Pi_{i=1}^m(h_i^{-1}h_{i-1})^{-1} \in \langle T \rangle$. Hence, $H=\langle \overline T \rangle$.

{\em $H$ is undistorted in $G$.}  Set $Q= \overline{T \cup T^{-1} \cup \{1\}}$. Then $Q$ is compact and symmetric. Therefore $H=\langle \overline T \rangle= \langle Q \rangle$. Let $|.|_Q$ denote the word length on $H$ with respect to $Q$, and let $|.|_F$ denote the word length on $G$ with respect to $F$. By the construction of $T$, every $g \in H$ can be written as a product of at most $|g|_F$ elements of $T^{-1} \subseteq Q$. Therefore $|g|_Q \leq |g|_F$. Since $Q$ is compact and $F$ contains a neighborhood of 1, there exists $N \in \mathbb N$ such that $Q \subseteq F^N$. Now let $g=q_1 \cdots q_m$, $q_i \in Q$, where $m= |g|_Q$. Since each $q_i \in F^N$, $g \in F^{Nm}$, and therefore $|g|_F \leq N|g|_Q$. Combining the two inequalities, we get $|g|_Q \leq |g|_F \leq N|g|_Q$ for all $g \in H$. Hence $H$ is undistorted in $G$.

{\em $H$ is open in $G$.} Suppose $H$ is not open. 

Let $\Phi: G \to Homeo(M)$ be the continuous map given by $\Phi(g)(x)=gx$, $x \in M, g \in G$. Equip $Homeo(M)$ with the topology of uniform convergence. Let $G'= \Phi(G)$. Define $G'_p= \{f \in G': fp=p\}$. Then $H= \Phi^{-1}(G'_p)$. Then $G'_p$ is not open in $G'$. There exists a sequence $\{f_n\}_n \in G' \setminus G'_p$ such that $f_n \to id_M$ uniformly. For each $n$ choose $g_n \in G$ such that $\Phi(g_n)=f_n$. Since $f_n \notin G'_p$, $g_np \neq p$. Uniform convergence of $\{f_n\}_n$ gives $\mathrm{sup}_{x \in M}d(g_nx,x) \to 0$. Then $d(g_np,p) \to 0$, hence $g_np \to p$. Since $g_np \neq p$, for each $n$, there exists $h_n \in H$ such that $h_ng_np \in K$. We first show that $\{h_n\}_n$ is wandering. Suppose not. Then up to passing to a subsequence, there is a compact set $C \subseteq G$ such that $h_n \in C$ for every $n$. Since the action is continuous and $C$ is compact, the family $\{\Phi(h): h \in C\}$ is uniformly equicontinuous. Therefore $d(h_ng_np,p)= d(h_ng_np,h_np) \to 0$. But $d(h_ng_np,p) \geq d(p,K)>0$, a contradiction. Therefore $\{h_n\}_n$ is wandering. By the convergence property, $h_n|_{M \setminus \{p\}} \to p$. By compactness of $K$, up to passing to a further subsequence, $h_ng_np \to q$ for some $q \in K$. Since $K \subseteq M \setminus \{p\}$, $q \neq p$. We now show that $h_ng_n|_{M \setminus \{p\}} \to p$ locally uniformly. Let $L \subseteq M \setminus \{p\}$ be a non-empty compact subset. Set $r:= d(p,L)>0$. Since $f_n \to id_M$ and $\Phi(g_n)=f_n$, $\mathrm{sup}_{x \in M} d(g_nx,x)<r/2$ for all sufficiently large $n$. Therefore for every $x \in L$, $d(g_nx,p) \geq d(x,p)- d(g_nx,x) \geq r/2$ for all sufficiently large $n$. Then $g_nL \subseteq M \setminus B(p,r/2)=:L'$, where $L'$ is a compact subset of $M \setminus \{p\}$. Therefore, $\mathrm{sup}_{x \in L} d(h_ng_nx,p)= \mathrm{sup}_{y \in g_nL} d(h_ny,p) \leq \mathrm{sup}_{y \in L'} d(h_ny,p) \to 0$. Hence $h_ng_n|_{M \setminus \{p\}} \to p$ locally uniformly. Also, we have $h_ng_np \to q$. Therefore $p$ is a conical limit point of $G$, a contradiction to our hypothesis. Hence $H$ is open.
\qed

We are now ready to define the relative hyperbolicity of locally compact groups in terms of convergence groups. In Section \ref{section 7}, we show that this is equivalent to Definition \ref{definition-tdrh-1}.

\begin{definition}\label{defn-rel-hyp-convergence-groups} 
Let $(G,\mathcal H)$ be a proper pair. We say that $G$ is hyperbolic relative to $\mathcal H$ if $G$ admits a proper isometric action on a proper hyperbolic space $Z$ with the following properties:
\begin{enumerate}
    \item the induced action of $G$ on $\partial Z$ is geometrically finite,
    %\item $(\partial Z)_c\cap (\partial Z)_{bp}=\varnothing,$
    \item elements of $\mathcal H$ and their conjugates are precisely the maximal parabolic subgroups for $G\curvearrowright \partial Z$.
\end{enumerate}
Moreover, we define the Gromov boundary of $Z$ as the {\em Bowditch boundary} of $(G,\mathcal H)$, denoted by $\partial_{rel}G$. 
\end{definition}

Next, we define the limit set of a subgroup $H$ of a group $G$ that acts as a convergence group on a compact Hausdorff space $M$.  

\begin{definition}[Limit set]
    The {\em limit set $\Lambda_H$} of $H$ is defined by
\[
\Lambda_H =
\left\{
b \in M:
\begin{aligned}
&\text{there is a wandering sequence } \{h_n\}_n \text{ in } H\\
&\text{such that } h_n|_{M \setminus \{a\}} \to b
\text{ locally uniformly for some } a \in M
\end{aligned}
\right\}.
\]
\end{definition}
We end this section with various useful properties of limit sets.
\begin{lemma}\label{lemma:limit-set-emptyiff-noncompact}
        The limit set $\Lambda_H$ of a subgroup $H$ of $G$ is non-empty if and only if $H$ is not relatively compact.
\end{lemma}
    \begin{proof}
         Let $H$ be not relatively compact. Then we can find a wandering sequence $\{h_n\}_n$ in $H$ by Lemma \ref{Non-compact subgroup contains wandering seq}. By the convergence property, $\{h_n\}_n$ has a collapsing subsequence. Therefore $\Lambda_H \neq\varnothing$. Conversely, let $\Lambda_H \neq\varnothing$. Suppose, if possible, $H$ is relatively compact. Then we cannot find any wandering sequence in $H$. Therefore $\Lambda_H=\varnothing$, a contradiction. Hence, $H$ is not relatively compact.
    \end{proof}
    
\begin{lemma}\label{Lambda_H is minimal}
        If $|\Lambda_H| \geq 2$, then $\Lambda_H$ is the minimal element in the family of $H$-invariant closed subsets of $M$ of cardinality at least $2$.
    \end{lemma}
    \begin{proof}
       By Lemma \ref{compact exhaustion}, we can write $G=\bigcup_i F_i$, where $F_i$'s are compact in $G$ and $F_i \subseteq \mathrm{int}(F_{i+1})$. Now, let $\{b_n\}_n$ be a sequence of points in $\Lambda_H$. Since $M$ is compact, up to passing to a subsequence, $\{b_n\}_n$ converges to some $b \in M$. Then for any $\epsilon >0$, there is $k \in \mathbb N$ such that $d(b_n,b) \leq \epsilon$ for all $n \geq k$, where $d$ is a metric on $M$. For each $b_n$, there exists a wandering sequence $\{h_{i,n}\}_i$ such that $h_{i,n}|_{M \setminus \{a_n\} }\to b_n$ for some $a_n \in M$. Fix three distinct points $p,q,r$ in $M$. For each $n$, since $a_n$ is equal to at most one of $p,q,r$, we can choose $p_n\neq q_n \in \{p,q,r\}$ such that $p_n,q_n \neq a_n$. Since the ordered pair $(p_n,q_n)$ can have at most six possibilities, without loss of generality, there exists a subsequence $\{n_k\}_k$ of $\{n\}$ such that $(p_{n_k},q_{n_k})=(p,q)$. %For these indices, consider the subsequence $(b_{n_k})_k$ of $(b_n)_n$, which converges to $b$. So we may assume that $p_n=p$ and $q_n=q$ for all n with $p \neq q \in M$. Fix $n$. 
       Since $p,q \neq a_{n_k}$ for all $k$, $h_{i,n_k}p \to b_{n_k}$ and $h_{i,n_k}q \to b_{n_k}$ as $i \to \infty$. We can choose $N(k)$ sufficiently large such that $d(h_{N(k),n_k}p, b_{n_k})\leq 1/k$, $d(h_{N(k),n_k}q, b_{n_k})\leq 1/k$  and $h_{N(k),n_k} \notin F_{n_k}$. Define $g_k:= h_{N(k),n_k}$. By construction, $\{g_k\}_k$ is a wandering sequence. Therefore, up to passing to a subsequence, there exist some $a,b' \in M$ such that $g_k|_{M \setminus \{a\}} \to b'$. Since $p \neq q$, at least one of them is different from $a$. Without loss of generality, suppose $p\neq a$. Then $g_kp \to b'$. On the other hand, $d(g_kp,b) \leq d(g_kp,b_{n_k})+ d(b_{n_k},b) \leq 1/k + d(b_{n_k},b) \to 0$ as $k \to \infty$. Therefore $g_kp \to b$ and thus $b=b'$. Hence $b \in \Lambda_H$ and $\Lambda_H$ is closed. Clearly, $\Lambda_H$ is $H$-invariant. 

        Now we show that for any $H$-invariant closed subset $N \subseteq M$ with $|N| \geq 2$, we have $\Lambda_H \subseteq N$. Let $b \in \Lambda_H$. Then there is a wandering sequence $\{h_n\}_n$ in $H$ such that $h_n|_{M \setminus \{a\}} \to b$ for some $a \in M$. Since $|N| \geq 2$, we can choose a point $c \in N \setminus \{a\}$. Therefore $h_nc \to b$. Since $N$ is $H$-invariant, $h_nc \in N$ for all $n$. Therefore, since $N$ is closed, $b \in N$. Hence $\Lambda_H \subseteq N$.
    \end{proof}
    
    \begin{lemma}\label{lemma:limit-set-of-parabolic-singleton}
        The limit set of a parabolic subgroup of $G$ is a singleton, i.e., consists of its unique fixed point. Conversely, if the limit set of a subgroup of $G$ is a singleton, then the subgroup is parabolic and the fixed point set is the limit set.
    \end{lemma}
    \begin{proof}
        Let $P$ be a parabolic subgroup of $G$ with a unique fixed point $p$. By definition, $P$ is not relatively compact and hence, by Lemma \ref{Non-compact subgroup contains wandering seq}, we can pick a wandering sequence $\{g_n\}_n$ in $P$. By the convergence property, it has a collapsing subsequence, i.e. up to passing to a subsequence, there are $a,b \in M$ such that $g_n|_{M \setminus \{a\}} \to b$ locally uniformly. Since $P$ does not contain any loxodromic element, by \cite[Lemma 20] {mathieu-dennis-locally-compact-convergence}, $a=b$. If $p \neq a$, then $g_np \to a$. Hence $a=p$, since $g_np=p$ for each $n$, which is a contradiction. Therefore $p=a=b$ and $p \in \Lambda_P$. Let, if possible, some $x \neq p$ belong to $\Lambda_P$. Then there is some wandering sequence $\{h_n\}_n$ in $P$ and $y \in M$ such that $h_n|_{M \setminus \{y\}} \to x$ locally uniformly. Therefore $x=y$ and hence $p \neq y$. Then $h_np \to x$, which implies $x=p$, a contradiction. Therefore $\Lambda_P= \{p\}$.

        For the converse, suppose $H$ be a subgroup of $G$ with $\Lambda_H = \{b\}$ for some $b \in M$. Then by Lemma \ref{lemma:limit-set-emptyiff-noncompact} $H$ is not relatively compact. Since $\Lambda_H$ is $H$-invariant, $hb=b$ for all $h \in H$. Therefore $H$ has a fixed point. Let, if possible, $H$ contain a loxodromic element $h$ with two distinct fixed points $p$ and $q$. Consider the sequence $\{h^n\}_n$. Since $\langle h \rangle$ is not relatively compact, $\{h^n\}_n$ is wandering. By the convergence property, up to passing to a subsequence, there exist $a',b' \in M$ such that $h^n|_{M \setminus \{a'\}} \to b'$ locally uniformly. Then $(a',b')=(p,q)$ or $(q,p)$. Without loss of generality, suppose $(a',b')=(p,q)$. Therefore $h^n|_{M \setminus \{p\}} \to q$ and $h^{-n}|_{M \setminus \{q\}} \to p$. Therefore, $p,q \in \Lambda_H$, a contradiction. Hence $H$ does not contain a loxodromic element, and $b$ is the unique fixed point of $H$ by Lemma \ref{lemma:fixed-point-is-unique}.
        \end{proof}
    \begin{lemma}\label{intersection of max. par. subgroup}
        The intersection of two distinct parabolic subgroups of $G$ with distinct fixed points is relatively compact.
    \end{lemma}
    \begin{proof}
        Let $P$ and $Q$ be two distinct parabolic subgroups of $G$ with distinct fixed points $p$ and $q$, respectively. Then, $\Lambda_{P \cap Q} \subseteq \Lambda_{P} \cap \Lambda_{Q}$. By Lemma \ref{lemma:limit-set-of-parabolic-singleton}, $\Lambda_{P}=\{p\}$ and $\Lambda_{Q}=\{q\}$, and hence $\Lambda_{P} \cap \Lambda_{Q} = \varnothing$. This implies that $\Lambda_{P \cap Q}=\varnothing$. Then by Lemma \ref{lemma:limit-set-emptyiff-noncompact}, $P \cap Q$ is relatively compact.
        \end{proof}

%%%%%%%%%%%%%%%%%%%%%%%%%%%%%%%%%%%%%%%%%%%%%%%%%%%%%%%%%%%%%%%%%%%%%%%%%%%%%%%%%%%%%%%%%%%%%%%%%%%%%%%%%%%%%%%%%%%%%%%%%%%%%%%%%%%%%%%

\section{Construction of an annulus system on $M$ and a path hyperbolic quasimetric on $\Theta_3(M) \cup M_{bp}$}\label{section 4}

Suppose a compactly generated locally compact group $G$ acts on a compact perfect Hausdorff topological space $M$ such that $M$ consists only of conical limit points and bounded parabolic points, and the quotient of $M_{bp}$ by $G$ is finite.  Let $\{x_1,\cdots,x_n\}$ be a set of orbit representatives of $M_{bp}$ under the action of $G$. The goal of this section is to construct an annulus system on $M$ and a path hyperbolic quasimetric on $\Theta_3(M) \cup M_{bp}$.

We start this section by recalling the notion of a bounded family of annuli given by Carette--Dreesen in \cite{mathieu-dennis-locally-compact-convergence}. The action of $G$ on $M$ induces a natural action on the closed subsets of $M$. Therefore, there is an action of $G$ on the collection of annuli of $M$ given by $gA=(gA^-,gA^+)$. An annulus system $\mathcal A$ is called {\em $G$-invariant} if, for any $g \in G$, we have $gA \in \mathcal A$ if and only if $A \in \mathcal A$ \cite[Definition 12]{mathieu-dennis-locally-compact-convergence}. Now assume that $\mathcal A$ is a $G$-invariant annulus system such that $\mathcal A/G$ is finite. Let $\mathcal A^*= \{A_i^*\}_{1 \leq i \leq m}$ be a collection of orbit representatives of $\mathcal A$ under the action of $G$.

\begin{definition}\cite[p. 810]{mathieu-dennis-locally-compact-convergence}
    A subfamily $\mathcal B \subseteq \mathcal A$ is said to be {\em bounded} if there exists a compact set $F \subset G$ such that $\mathcal B \subseteq F \mathcal A^*$.
\end{definition}

 \begin{remark}
     First of all, we prove the following results, which are analogous to Lemma 6.1, 6.2, 6.3 and 6.4 in \cite{yaman-relhyp}, which are Lemma \ref{lemma 6.1,2,4 of yaman}(1),(2), \ref{existence of compact set} and \ref{lemma 6.1,2,4 of yaman}(4) below, respectively. Proofs of these lemmas are not straightforward from the proofs in the discrete setting, since in our case we have a proper action of $G$ on $\Theta_3(M)$ instead of a properly discontinuous action and a convergence action in terms of a wandering sequence instead of an infinite sequence. 
     %Lemma \ref{lemma 6.1,2,4 of yaman}(1) is proved for non-conical limit points instead of bounded parabolic points.
     In the statement of Lemma \ref{lemma 6.1,2,4 of yaman}, the finite subfamily of an annulus system is replaced by a bounded subfamily. Lemma \ref{lemma 6.1,2,4 of yaman} and \ref{existence of compact set} will be used to construct the required annulus system on $M$ in the proof of Proposition \ref{existence of annuli} below.
 \end{remark}
\begin{lemma}\label{lemma 6.1,2,4 of yaman} We have the following:
\begin{enumerate}
     \item $\mathcal C:= \{A \in \mathcal A: K<A<\{x\}\}$ is bounded for any bounded parabolic point $x \in M$ and any compact subset $K$ of $M \setminus \{x\}$ of cardinality at least 2.
     \item $\mathcal D:=\{A \in \mathcal A: \{x,y\}<A< \{z,w\}\}$ is bounded where $x,y,z,w$ are four points of $M$.
     \item For all $\epsilon > 0$, $\mathcal E_{\epsilon}:=\{A \in \mathcal A: \lambda(A) \geq \epsilon\}$ is bounded.
    \end{enumerate}
\end{lemma}
\begin{proof}
    Since $G$ is second countable and locally compact, by Lemma \ref{compact exhaustion} $G=\bigcup_n F_n$ with $F_n \subseteq \mathrm{int} F_{n+1}$, $F_n$ is compact in $G$ for each $n$. Fix a representative $A=A_k^*$.
    \begin{enumerate}
        \item Define $P_k:= \{g \in G: K<gA<\{x\}\}$. Then every element of $\mathcal C$ is $gA_k^*$ for some $k$ and $g \in P_k$. We claim that each $P_k$ is contained in a compact subset of $G$. Suppose not. Then for each $n$, there is some $g_n \in P_k \setminus F_n$. By Lemma \ref{compact set lies inside some K_n}, there is some $N \in \mathbb N$ such that any compact set in $G$ lies in $F_N$. Hence $\{g_n\}_n$ is a wandering sequence. Let $h_n=g_n^{-1}$. Therefore by Lemma \ref{inverse seq} $\{h_n\}_n$ is also wandering. Since $K<g_nA$, $K \subseteq g_n(\mathrm{int} A^-$) and since $g_nA<\{x\}$, $x \in g_n(\mathrm{int} A^+)$. Therefore, $h_nK \subseteq A^-$ and $h_nx \in A^+$. Since $\{h_n\}_n$ is wandering, up to passing to a subsequence, there exist $a,b \in M$ such that $h_n|_{M \setminus \{a\}} \to b$ locally uniformly. Since $|K| \geq 2$, we can choose $y \in K \setminus \{a\}$. Therefore, $h_ny \to b$ and $h_ny \in A^-$, which implies $b \in A^-$. If $a \neq x$, $h_nx \to b$ and $h_nx \in A^+$, hence $b \in A^+$, a contradiction since $A^- \cap A^+ = \varnothing$. Therefore $a=x$. Up to passing to a subsequence, $h_nx \to z$ for some $z \in A^+$. So $z \neq b$. Therefore, $h_n|_{M \setminus \{x\}} \to b$ locally uniformly and $h_nx \to z \neq b$. Hence $x$ is a conical limit point, a contradiction by Proposition \ref{proposition:bounded-parabolic-is-not-conical}. Therefore $P_k \subseteq C_k$ for some compact set $C_k$ in $G$. Put $F=\bigcup_k C_k$, which is compact. Therefore $\mathcal C \subseteq F \mathcal A^*$.
        
        \item Define $Q_k:= \{g \in G: \{x,y\}<gA<\{z,w\}\}$. Then every element of $\mathcal D$ is $gA_k^*$ for some $k$ and $g \in Q_k$. We claim that each $Q_k$ is contained in a compact subset of $G$. Suppose not. Then for each $n$, there is some $g_n \in Q_k \setminus F_n$. By Lemma \ref{compact set lies inside some K_n}, there is some $N \in \mathbb N$ such that any compact set in $G$ lies in $F_N$. Hence $\{g_n\}_n$ is a wandering sequence. Let $h_n=g_n^{-1}$. Therefore $\{h_n\}_n$ is also wandering by Lemma \ref{inverse seq}. Now, $x,y \in g_n(\mathrm{int} A^-$) and $z,w \in g_n(\mathrm{int} A^+$). Therefore, $h_nx,h_ny \in A^-$, $h_nz,h_nw \in A^+$. Since $\{h_n\}_n$ is wandering, up to passing to a subsequence, there exist $a,b \in M$ such that $h_n|_{M \setminus \{a\}} \to b$ locally uniformly. Since $x \neq y$ and $z \neq w$, without loss of generality we can suppose $x \neq a$ and $z \neq a$. Therefore $h_nx \to b$ and $h_nz \to b$. Hence $b \in A^- \cap A^+$, a contradiction.  Therefore $Q_k \subseteq D_k$ for some compact set $D_k$ in $G$. Put $F=\bigcup_k D_k$, which is compact. Therefore $\mathcal D \subseteq F \mathcal A^*$.
        
        \item Define $R_k:= \{g \in G: \lambda(gA) \geq \epsilon\}$. Then every element of $\mathcal E_{\epsilon}$ is $gA_k^*$ for some $k$ and $g \in R_k$. We claim that each $R_k$ is contained in a compact subset of $G$. Suppose not. Then for each $n$, there is some $g_n \in R_k \setminus F_n$. By Lemma \ref{compact set lies inside some K_n}, there is some $N \in \mathbb N$ such that any compact set in $G$ lies in $F_N$. Hence $\{g_n\}_n$ is a wandering sequence. Then, up to passing to a subsequence, there exist $a,b \in M$ such that $g_n|_{M \setminus \{a\}} \to b$ locally uniformly. Since $A^- \cap A^+ = \varnothing$, suppose $a \notin A^-$. Since $A^-$ is closed in $M$, it is a compact subset of $M \setminus \{a\}$. Therefore $g_nA^- \to b$, which implies $d(g_nz,b) \to 0$ as $n \to \infty$ for all $z \in A^-$. Hence, diam $(g_nA^-) \leq 2 \text{ sup}_{z \in A^-} d(g_nz,b) \to 0$. But diam $(g_nA^-) \geq \lambda(g_nA) \geq \epsilon$ for all $n$, a contradiction. Therefore $R_k \subseteq E_k$ for some compact set $E_k$ in $G$. Put $F=\bigcup_k E_k$, which is compact. Therefore $\mathcal E_{\epsilon} \subseteq F \mathcal A^*$.
    \end{enumerate} 
\end{proof}

\begin{lemma}\label{existence of compact set}
    There exists a compact subset $L$ of $M \setminus \{x_1,\cdots ,x_n\}$ of cardinality at least 2 such that Stab$_G(x_i)L= M \setminus \{x_i\}$ for all $i$.
\end{lemma}
\begin{proof}
    Since each $x_i$ is a bounded parabolic point, there exists a compact set $K_1 \subseteq M \setminus \{x_1\}$ such that $M \setminus \{x_1\}=$ $Stab_G(x_1)K_1$. Moreover, $Stab_G(x_1)$ acts on $M \setminus \{x_1\}$ properly. Consider the compact set $K'_1 = K_1 \cup \{x_2, \cdots ,x_n\} \subseteq M \setminus \{x_1\}$. Since $Stab_G(x_1)$ is not relatively compact, there exists $g \in Stab_G(x_1)$ such that $gK'_1 \cap K'_1 = \varnothing$. Let $L_1:=gK'_1$. Now, $M \setminus \{x_1\}= Stab_G(x_1)K_1 \subseteq Stab_G(x_1) K'_1= Stab_G(x_1)(gK'_1)=Stab_G(x_1)L_1$. Also, $L_1 \subseteq M \setminus \{x_1\}$ and $Stab_G(x_1)$ fixes $x_1$, hence $Stab_G(x_1)L_1 \subseteq M \setminus \{x_1\}$ . Hence we can find a compact set $L_1$ of $M \setminus \{x_1, \cdots, x_n\}$ such that $Stab_G(x_1)L_1= M \setminus \{x_1\}$. We perform the same construction for all $i \in \{2, \cdots,n\}$ to obtain the compact sets $L_i \subseteq M \setminus \{x_1, \cdots, x_n\}$ such that $M \setminus \{x_i\}= Stab_G(x_i)L_i$. Define $L:= \bigcup_i L_i$, which is compact. Therefore, $L \subseteq M \setminus \{x_1, \cdots x_n\}$. Since $L_i \subseteq L$, $M \setminus \{x_i\}= Stab_G(x_i)L_i \subseteq Stab_G(x_i)L$ for all $i$. Also, $Stab_G(x_i)L \subseteq Stab_G(x_i)(M \setminus \{x_i\}) \subseteq M \setminus \{x_i\}$. Therefore,  $Stab_G(x_i)L= M \setminus \{x_i\}$.
\end{proof}

    The following proposition gives the required system of annuli $\mathcal A$. By the construction, the set $\Xi$ of conical points of $\mathcal A$ equals the set of conical limit points of $M$, $M \setminus \Xi$ equals the set of bounded parabolic points of $M$, and $\mathcal A$ satisfies $(A1),(A2),(A3)$.

\begin{proposition}\label{existence of annuli}
     For a fixed $\chi >0$, there exists a symmetric, $G$-invariant annulus system $\mathcal A$ defined on $M$ such that $\mathcal A$ satisfies $(A1), (A2), (A3)$ with the set of conical points $\Xi$ of $\mathcal A$ as the set of conical limit points of $M$ and $M \setminus \Xi$ as the set of bounded parabolic points of $M$, and such that $(x|y) \geq \chi$ for every distinct $x, y \in M \setminus \Xi$.
\end{proposition}

 To prove the above proposition, we need the following two lemmas.
 \begin{lemma}\label{equicontinuity}
     If $F \subset G$ is compact and $\epsilon>0$, there exists $\gamma>0$ such that $d(gx,gx')< \epsilon$ for all $x,x' \in M$ satisfying $d(x,x')< \gamma$ for each $g \in F$.
 \end{lemma}
 \begin{proof}
     Suppose not. Then for each $n \in \mathbb N$ there are $g_n \in F$ and $x_n,x'_n \in M$ with $d(x_n,x'_n)< \frac{1}{n}$ but $d(g_nx_n,g_nx'_n)\geq \epsilon$. Since $F$ and $M$ are compact, up to passing to subsequences, $g_n \to g$, $x_n \to x$ for some $g \in F$, $x \in M$. Now, $d(x'_n,x) \leq d(x_n,x'_n)+d(x_n,x) \to 0$ as $n \to \infty$. So $x'_n \to x$. Therefore $d(g_nx_n,g_nx'_n) \to d(gx,gx) = 0$ as $n \to \infty$, a contradiction.
 \end{proof}
 \begin{lemma}\label{finding new annuli}
     Suppose $\mathcal A$ is a $G$-invariant annulus system on $M$. Let $A \in \mathcal A$, $a \in \mathrm{int} A^{\sigma}$  where $\sigma \in \{-,+\}$, $F \subset G$ be compact and $\epsilon >0$. Then there is an annulus $A'$ such that $A'^{- \sigma}= A^{- \sigma}$, $a \in \mathrm{int} A'^{ \sigma}$, $A'^{\sigma} \subseteq A^{ \sigma}$ and diam$(gA'^{ \sigma}) \leq \epsilon$ for all $g \in F$.
 \end{lemma} 
 \begin{proof}
     Use Lemma \ref{equicontinuity} for $F$ and $\epsilon$ and take $A'^{ \sigma}= \overline{B}(a,r)$ with $r< \gamma/2$ small enough so that $\overline{B}(a,r) \subset \mathrm{int}A^{\sigma}$.
 \end{proof}
 \textbf{Proof of Proposition \ref{existence of annuli}:} Let $L$ be a compact set obtained by Lemma \ref{existence of compact set}. We choose an annulus $A_0$ such that $L < A_0< \{x_1\}$. Take $\epsilon_0=\mu(A_0)$. There is a compact set $F$ containing $\{g \in G: \lambda(gA_0) \geq \epsilon_0 / 2\}$, see the proof of Lemma \ref{lemma 6.1,2,4 of yaman}(3). Now we use Lemma \ref{finding new annuli} for this $F, A_0^+, x_i, \epsilon_{0}/4$ and call the annulus thus obtained as $A^1_1$. For $g \in F$, $\lambda(gA^1_1) \leq \epsilon_0/4$. Since $(A^1_1)^+ \subseteq A_0^+$, $\lambda(gA^1_1) \leq \lambda(gA_0)$. So for $g \notin F$, $\lambda(gA^1_1) < \epsilon_0/2$. As $\mu(A^1_1) \geq \mu(A_0) \geq \epsilon_0/2$, $\lambda(gA^1_1)<\mu(A^1_1)$ for all $g \in G$.

 Now we choose $A_0$ such that $L < A^1_1 < A_0 < \{x_1\}$ where $L=M \setminus$ int ${A^1_1}^+$. The same argument of the previous construction gives an annulus $A^1_2$, taking $\epsilon_0=$min$\{\mu(A^1_1), \mu(A_0)\}$.

  We continue similarly to construct such annuli until we have $L < A_1^1 < \cdots < A^1_{[\chi]}< \{x_1\}$ with $\lambda(gA^1_j) \leq$ min$\{\mu(A^1_
k):k \leq j\}$ for all $j \in \{1, \cdots, [\chi]\}$ and all $g \in G$. Performing the same construction for each $i \in \{1, \cdots, n\}$, we get annuli $A^i_j$ with $L < A_1^i < \cdots < A^i_{[\chi]}< \{x_i\}$ such that $\lambda(gA^i_j) \leq$ min$(\{\mu(A^i_
k):k \leq j\} \cup \{\mu(A^l_
k):,1 \leq k \leq [\chi], l<i\})$ for all $g \in G$.

Write $\mathcal C=\{gA^i_j,-gA^i_j:i \in \{1, \cdots, n\}, j \in \{1, \cdots, [\chi]\},g \in G\}$. It is clear that $\mathcal C$ is $G$-invariant, symmetric, and $\mathcal C/G$ is finite.

Write $\mu= \mathrm{min}\{\mu(A^i_j):i \in \{1,\cdots,n\}, j \in \{1,\cdots,[\chi]\}\}$ and fix a compact subset $K$ of $M \setminus \{x_1,\cdots,x_n\}$. We will construct a sequence of $G$-invariant, symmetric annulus systems $\mathcal B(r)$ using a recursive argument on $r \in \mathbb N$ with $\mathcal B(r)/G$ finite. For $r \geq 1$ let $\mu'_r$ be the minimal value of $\{\mathrm{max} \mu(gB):g \in G\}$ as $B$ varies in $\cup_{m=1}^r \mathcal B(m)$ and $\mu'_0= 1$. Since $\cup_{m=1}^r \mathcal B(m)/G$ is finite, $\mu'_r>0$ for all $r$.

For all $r \geq 1$, we assume inductively that $\mathcal B(r)$ satisfies the following:
\begin{enumerate}
    \item there exists a finite set $\{ B^r_i\}_{i=1}^{q_r}$ of $G$-orbit representatives of $\mathcal B(r)$ with $\mu(B^r_i) \geq 1/(r+1)$,
    \item $\lambda(B) < \mathrm{min}\{\mu,\mu'_{r-1}, 1/(r+1)\}$ for all $B \in \mathcal B(r)$,
    \item for all $i \in \{1,\cdots,n\}$ there is no element of $\mathcal B(r)$ which separates $x_i$ and $K$,
    \item if $d(x,y)\geq 1/r$, then some element of $\mathcal B(r)$ separates $x$ and $y$.
    
\end{enumerate}
Suppose that we have obtained this up to a fixed $r$. Now we describe the construction for $\mathcal B(r+1)$. Given $x,y$ with $d(x,y) \geq 1/(r+1)$ we can choose an annulus $B_0$ with
$x <B_0 < y$ and $\mu(B_0)>1/(r+2)$. Put $\epsilon_1= \mathrm{min}\{\mu, \mu'_r,1/(r+2)\}$. There is a compact set $F$ containing $\{g \in G: \lambda(gB_0) \geq \epsilon_1\}$, $\{g \in G:K<gB_0<\{x_i\}\}$ and $\{g \in G:K<g(-B_0)<\{x_i\}\}$ for each $i$, see the proofs of Lemma \ref{lemma 6.1,2,4 of yaman}. Applying Lemma \ref{finding new annuli} twice for $F$, first with $B_0^-,x$ and then with $B_0^+,y$, $\epsilon < \mathrm{min}\{\epsilon_1, \mathrm{diam}K\}$, we obtain an annulus $B(\omega)$ which satisfies:
\begin{enumerate}
    \item[(5)] $\mu(B(\omega)) \geq 1/(r+2)$: Since $B(\omega)^- \subseteq B_0^-$ and $B(\omega)^+ \subseteq B_0^+$, $\mu(B(\omega) \geq \mu(B_0)>1/(r+2)$.
    \item[(6)] $\lambda(gB(\omega)) < \epsilon_1$= min$\{\mu,\mu'_{r}, 1/(r+2)\}$: By Lemma \ref{finding new annuli}, for $g \in F$, $\lambda(gB(\omega) \leq \epsilon < \epsilon_1$. For $g \notin F$, $\lambda(gB(\omega) \leq \lambda(gB_0) < \epsilon_1$.
    \item[(7)] for all $i \in \{1,\cdots,r\}$ there is no $g \in G$ such that $gB(\omega)$ separates $x_i$ and $K$: If $g \in F$, $\mathrm{diam} (gB(\omega)^-)$, $\mathrm{diam} (gB(\omega)^+) \leq \epsilon$ by Lemma \ref{finding new annuli}. So, $\mathrm{diam} (gB(\omega)^-), \mathrm{diam} (gB(\omega)^+) \leq \mathrm{diam} K$. Then $gB(\omega)^-, gB(\omega)^+$ cannot contain $K$. Hence $gB(\omega)$ does not separate $x_i$ and $K$. If $g \notin F$, then $K \not\subseteq gB_0^-$ and  $K \not\subseteq gB_0^+$. Then $K \not\subseteq gB(\omega)^-$ and $K \not\subseteq gB(\omega)^+$. Hence $gB(\omega)$ does not separate $x_i$ and $K$.
\end{enumerate}
The sets $\mathrm{int}B(\omega)^-\times \mathrm{int}B(\omega)^+$ cover the compact set $\{(x,y):d(x,y) \geq 1/(r+1)\}$. Choose a finite subcover, say, $\{(x,y):d(x,y) \geq 1/(r+1)\}=\cup_{k=1}^{q_{r+1}}(\mathrm{int}B(\omega_k)^-\times \mathrm{int}B(\omega_k)^+)$. Write $B^{r+1}_k=B(\omega_k)$ for all $k \in \{i,\cdots,q_{r+1}\}$, and let $\mathcal B(r+1)=\{(gB^{r+1}_k)^-,(gB^{r+1}_k)^+:k=1,\cdots,q_{r+1},g \in G\}$.  Clearly $\mathcal B(r+1)$ is $G$-
invariant, symmetric and $\mathcal B(r+ 1)/G$ is finite. Then (1)-(4) hold for $\mathcal B(r+1)$. Let $\mathcal B=\cup_r\mathcal B(r)$.

Consider the system of annuli $\mathcal A= \mathcal C \cup \mathcal B$ which is $G$-invariant and symmetric. Let $x,y$ be two distinct bounded parabolic points. Then it can be shown that $(x|y)\geq \chi$ using a similar argument to show this inequality for two distinct bounded parabolic points $x,y$ in the proof of Proposition 6.5 of \cite{yaman-relhyp}. We can also prove similarly to \cite[Proposition 6.5]{yaman-relhyp} that $\Xi$ is the set of conical limit points of $M$ and $M \setminus \Xi$ is the set of bounded parabolic points of $M$.

Now suppose, on the contrary, $\mathcal A$ does not satisfy (A1), i.e., there are four distinct points $x,y,z,w \in M$ such that $(xy|zw) > 0$ and $(xz|yw) > 0$, i.e., there are two annuli $A,B$ of $\mathcal A$ such that $\{x,y\} < A <\{z,w\}$ and $\{x,z\} < B < \{y,w\}$. Therefore, $\mu(A) \leq \lambda(B)$ and  $\mu(B) \leq \lambda(A)$. There are three possible cases. If $A,B \in \mathcal C$, we can find $j,k \in \{1,\cdots,[\chi]\}, i,l \in \{1,\cdots, n\}$ and $g \in G$ such that after translating $A$ by an element of $G$ we can assume $A = A^i_j$ and $B = gA^l_k$. Then $\lambda(gA^k_l)<\mu(A^i_j)$, which contradicts $\mu(A)\le\lambda(B)$. If $A\in\mathcal B(r)$, $B\in\mathcal B(m)$ with $m\le r$, translate $B$ so that $B=B^r_k$ if $m=r$, or $\mu(B)=max \{\mu(gB):g \in G\} \geq \mu'_m \geq \mu'_{r-1}$ if $m<r$. Then (2) and (1) give $\lambda(A)<\mu(B)$, contradicting $\mu(B)\le\lambda(A)$. If $A\in\mathcal C$ and $B\in\mathcal B$, translate $A$ to some $A^i_j$. Then $\lambda(B)<\mu\le\mu(A)$, a contradiction.

Now we show that $\mathcal A$ satisfies (A2). Let $\epsilon=\mathrm{min}\{d(x,y),d(z,w)\}$ and $r>1/\epsilon$. Any $A$ with $\{x,y\}<A<\{z,w\}$ has $\lambda(A) \geq \epsilon>1/r$, so by (2) $A\in\mathcal C\cup\bigcup_{k<r}\mathcal B(k)$. This system has a finite quotient under the action of $G$. By Lemma \ref{lemma 6.1,2,4 of yaman}(2) the annuli separating $\{x,y\}$ from $\{z,w\}$ form a bounded family, so by Lemma 4 of \cite{mathieu-dennis-locally-compact-convergence} $(xy|zw)<\infty$.

Suppose, on the contrary, $\mathcal A$ does not satisfy (A3). Then there are $w_i\in M\setminus\{x,y,z\}$ converging to $x$  such that for all $i$ either $(xy|w_iz) \neq 0$ or $(xz|w_iy) \neq 0$. Without loss of generality, suppose $(xy|w_iz) \neq 0$. Therefore there is an infinite sequence of annuli $A_i$ with $\{x,y\}<A_i<\{w_i,z\}$. Let $\epsilon=\mathrm{min}\{d(x,y),d(x,z)\}$. Then for large $i$, $d(x,w_i) < \epsilon/2$, then $d(z,w_i) \geq \epsilon/2$, so $\lambda(A_i) \geq \epsilon/2$. By (2) all $A_i \in \mathcal C\cup\bigcup_{k<r}\mathcal B(k)$. Since this system has a finite quotient under the action of $G$, after passing to a subsequence $A_i=g_i^{-1}A$ for a fixed annulus $A$. Then $\{g_ix,g_iy\}<A<\{g_iw_i,g_iz\}$. Therefore $d(g_ix,g_iw_i)\ge\mu(A)>0$. If $\{g_i\}_i$ has a subsequence in a compact set $F\subset G$, then Lemma \ref{equicontinuity} for $F$ gives $d(g_ix,g_iw_i)\to 0$ since $w_i\to x$. This is a contradiction. Hence $\{g_i\}_i$ is wandering, and hence there exist $a,b \in M$ after passing to a subsequence $g_i|_{M \setminus \{a\}} \to b$ locally uniformly. If $x=a$, then $g_iy\to b$ and $g_iz\to b$ with $g_iy\in A^-$ and $g_iz\in A^+$. If $x\neq a$, then $g_ix\to b$ and $g_iw_i\to b$ with $g_ix\in A^-$ and $g_iw_i\in A^+$. Either way, $b\in A^-\cap A^+$, which is impossible.
\qed

%%%%%%%%%%%%%%%%%%%%%%%%%%%%%%%%%%%%%%%%%%%%%%%%%%%%%%%%%%%%%%%%%%%%%%%%%%%%%%%%%%
   By Lemma 3.7 in \cite{yaman-relhyp}, since the annulus system $\mathcal A$ obtained by Proposition \ref{existence of annuli} satisfies (A1),(A2),(A3), it satisfies the following condition also:

$(A5):$ There exists $\xi$ such that for every $a \neq b, c \neq d$ and for every sequence $\{a_i\}, \{b_j\}, \{c_k\}, \{d_l\}$ in $M$ satisfying $a_i \to a, b_j \to b, c_k \to c$ and $d_l \to d$ we have  $(a_ib_j|c_kd_l) \simeq_{\xi} (ab|cd) < \infty$ for sufficiently large $i, j, k, l$. 

 Now we recall the construction of a hyperbolic quasimetric on $\Theta_3(M)\cup M_{bp}$. The construction is obtained from a system of annuli on $M$ satisfying conditions $(A1), (A2)$, and $(A3)$. It was introduced by Yaman \cite{yaman-relhyp} based on the work of Bowditch \cite{bowditch-jams}. Yaman defined the quasimetric $\rho$ on $\Theta_3(M)\cup M_{bp}$ by

\hspace{2cm}$\rho(a,b)=(a|b),$

\hspace{2cm}$\rho(a,(l_1,l_2,l_3))= \text{max}\{(a|l_il_j) \text{ where } i \neq j\},$

\hspace{2cm}$\rho((l_1,l_2,l_3),(n_1,n_2,n_3))= \text{max}\{(l_il_j|n_kn_l) \text{ where } i \neq j \text{ and }k \neq l\},$

where $(l_1,l_2,l_3), (n_1,n_2,n_3) \in \Theta_3(M)$ and $a,b \in M_{bp}$. 

The proof of the following proposition is similar to that of Proposition 5.7 and Lemma 4.5 in \cite{yaman-relhyp}, by replacing $\Pi$ by $M_{bp}$.

\begin{proposition}\label{Mnc is quasidense}
We have the following:
\begin{enumerate} 
\item If $M_{bp} \neq \varnothing$ and, for every distinct $x,y \in M_{bp}$, $(x|y) \geq \chi$ provided that $\chi \geq \xi+3$, where $\xi$  is the constant defined by Property $(A5)$, then $M_{bp}$ is quasidense in $\Theta_3(M)$, i.e., every triple in $\Theta_3(M)$ lies within $\rho$-distance $r$ of some point of $M_{bp}$.
\item  If $M_{bp}$ is quasi-dense in $\Theta_3(M)$, then $(M_{bp}, \rho|_{M_{bp}})$ is a path quasimetric
hyperbolic space.
         \end{enumerate}
    \end{proposition}
    By construction of the annulus system $\mathcal A$ in Proposition \ref{existence of annuli}, since $(x|y) \geq \chi$ for any $x,y \in M_{bp}$ and any $\chi > 0$, it is clear that $M_{bp}$ is quasidense in $\Theta_3(M)$ by Proposition \ref{Mnc is quasidense}(1). Now by Proposition \ref{Mnc is quasidense}(2), $(M_{bp},\rho|_{M_{bp}})$ is a path quasimetric hyperbolic space.
%%%%%%%%%%%%%%%%%%%%%%%%%%%%%%%%%%%%%%%%%%%%%%%%%%%%%%%%%%%%%%%%%%%%%%%%%%%%%%%%%%%%%%%%%%%%%%%%%%%%%%%%%%%%%%%%%%%%%%%%%%%%%%%%%%%%%%%%%%%%%%%%%%%%%%%%%%%%%
\section{Equivalence of definitions of relative hyperbolicity}\label{section 5}
The goal of this section is to prove an equivalence of Definition \ref{definition-tdrh-1} and Definition \ref{defn-rel-hyp-convergence-groups}. In \cite{bowditch-relhyp}, Bowditch established the equivalence of two characterizations of discrete relatively hyperbolic groups. The first one is dynamical, in terms of a properly discontinuous geometrically finite action on a proper hyperbolic space, where every limit point of that space is either a conical limit point or a bounded parabolic point. The other one is geometrical, in terms of a cofinite action on a connected fine hyperbolic graph. Following Bowditch's techniques, with minor modifications, we generalize the proof of this equivalence to the locally compact setting. 
\begin{remark}
    For proving the equivalence, we need to modify Lemmas 6.3, 6.6, and 6.7 of \cite{bowditch-relhyp} in the case of locally compact groups, which are Lemma \ref{analog of lemma 6.3 of bowditch}, \ref{analog of lemma 6.6 of bowditch}, \ref{analog of lemma 6.7 of bowditch} below, respectively. Once we have Lemma \ref{analog of lemma 6.3 of bowditch}, Lemma 6.4 of \cite{bowditch-relhyp} holds similarly in the case of locally compact groups. Lemma \ref{analog of lemma 6.6 of bowditch} is used to prove Lemma \ref{analog of lemma 6.7 of bowditch}, and then, using the analog of Lemma 6.4 of \cite{bowditch-relhyp} and Lemma \ref{analog of lemma 6.7 of bowditch}, the analog of \cite[Lemma 6.8]{bowditch-relhyp} also holds. Suppose $X$ is a proper hyperbolic space on which a locally compact group $H$ acts properly and isometrically. Since $H$ is not countable in a locally compact setting, the proofs of Lemma 6.9 and hence Lemma 6.10 of \cite{bowditch-relhyp} do not follow straightforwardly here. However, if $(\partial X)_{bp}$ is countable, the proofs of Lemma 6.10, Proposition 6.11, and Proposition 6.13 in \cite{bowditch-relhyp} carry over to the setting of locally compact groups. Also, since we have Lemma \ref{analog of lemma 6.3 of bowditch}, the analog of \cite[Proposition 6.12]{bowditch-relhyp} holds in our setup (which is used in the proof of Theorem \ref{rhg-1} below). The analog of \cite[Proposition 6.13]{bowditch-relhyp} is used in the proof of Theorem \ref{rhg-2}. 
\end{remark} 
\begin{lemma}\label{analog of lemma 6.3 of bowditch}
    Suppose that $p$ is a parabolic point and $B$ is an $H$-invariant horoball about $p$. Then $p$ is a bounded parabolic point of $\partial X$ if and only if $(fr B)/Stab_H(p)$ is compact, where $fr B$ is the frontier of $B$.
\end{lemma}
\begin{proof}
    Using \cite[Lemma 2.21]{combinationlocallyquasiconvexhyperbolic}, the proof follows in a similar way to \cite[Lemma 6.3]{bowditch-relhyp}.
\end{proof}
\begin{lemma}\label{analog of lemma 6.6 of bowditch}
     Suppose $p$ is a bounded parabolic point and $h$ is a $Stab_H(p)$-invariant horofunction on $X$. If $x \in X$, then there is some $a \geq 0$ such that $h(gx) \leq a$ for every $g \in H$.
\end{lemma}
\begin{proof}
    Suppose, if possible, there is a sequence $\{g_n\}_n$ in $Stab_H(p)$ with $h(g_nx) \to \infty$. Then each $g_nx$ has a bounded distance from a geodesic ray tending to $p$ \cite[p.35]{bowditch-relhyp}. Then $p$ will be a conical limit point, a contradiction by Proposition \ref{proposition:bounded-parabolic-is-not-conical}.
\end{proof}
\begin{lemma}\label{analog of lemma 6.7 of bowditch}
     Suppose that $\Pi \subseteq \partial X$ is an $H$-invariant set of bounded parabolic points with $\Pi/H$ finite. Let $h_p$ be a horofunction about $p$ such that $h_{gp}(x)= h_p(g^{-1}x)$ for all $x \in X$, $g \in H$ and $p \in \Pi$. Suppose $x \in X$. Then, $h_p(x) \to - \infty$ as $p$ varies over $\Pi$(i.e., $\{p \in \Pi: h_p(x) \geq t\}$ is finite for all $t \in \mathbb R)$.
\end{lemma}
\begin{proof}
     Let $p \in \Pi$. By the analog of \cite[Lemma 6.4]{bowditch-relhyp}, the closure of $h_{p}^{-1}[b,c]$ has compact quotient under $Stab_H(p)$ for any $b<c$. Therefore there is a compact set $W \subseteq \overline{h_{p}^{-1}[b,c]}$ such that $Stab_H(p)W= \overline{h_{p}^{-1}[b,c]}$. Now suppose $g \in Stab_H(p)$ satisfies $h_{p}(g^{-1}x) \in [b,c]$. Setting $z:= g^{-1}x$, $z \in h_{p}^{-1} [b,c] \subseteq \overline{h_{p}^{-1} [b,c]}$. Therefore, $z=g'w$ for some $g' \in Stab_H(p)$ and $w \in W$. Hence $x \in gg'W$. Let $E= \{x\} \cup W$, which is compact. By properness of the action of $H$ on $X$, the set $F:=\{f \in Stab_H(p): fE \cap E \neq \varnothing\}$ is relatively compact. Now, $gg' \in F \subseteq \overline F$. Therefore, $g \in \overline Fg'^{-1} \subseteq \overline FStab_H(p)$. Since $Stab_H(p)$ is open, $H/Stab_H(p)$ is discrete. The image of $\overline F$ in $H/Stab_H(p)$ under the continuous quotient map is compact, hence finite. Now, $\{gStab_H(p): h_{p}(g^{-1}x) \in [b,c]\}$ is a subset of this finite set, hence finite. Since $\Pi/H$ is finite, it is enough to prove the result for the case where $\Pi$ is the orbit of a single point, say $p_0$.
     Now take any $p \in \Pi$. Then $p= gp_0$ for some $g \in H$. There is a bijective correspondence between $H/Stab_H(p_0)$ and $Hp_0$. Since $\{gStab_H(p_0): h_{p_0}(g^{-1}x) \in [b,c]\}$ is finite, the corresponding set of points $\{gp_0: h_{p_0}(g^{-1}x) \in [b,c]\}$ under this bijection is also finite. Then $\{p \in Hp_0 : h_p(x) \in [b,c]\}$ is finite.  By Lemma \ref{analog of lemma 6.6 of bowditch}, there is some $a \geq 0$ such that $h_{p_0}(g^{-1}x) \leq a$. Now we have $h_p(x)=h_{p_0}(g^{-1}x)\leq a$. So $\{p:h_p(x) \geq t\}=\varnothing$ for $t>a$, and for $t \leq a$ it equals $\{p:h_p(x) \in [t,a]\}$, which is finite.
\end{proof}

\begin{theorem}\label{rhg-1}
    Let $G$ be a compactly generated locally compact group hyperbolic relative to a collection of subgroups $\mathcal H$ in the sense of Definition \ref{definition-tdrh-1}. Then, $G$ is hyperbolic relative to the collection of non-compact subgroups in $\mathcal H$ in the sense of Definition \ref{defn-rel-hyp-convergence-groups}, i.e. $G$ admits a proper isometric action on a proper hyperbolic space $Z$ with the following properties:
    \begin{enumerate}
\item the induced action of $G$ on $\partial Z$ is geometrically finite,
%\item $(\partial Z)_c \cap (\partial Z)_{bp} = \varnothing$,
\item the non-compact subgroups in $\mathcal H$ and their conjugates are precisely the maximal parabolic subgroups of $G$.
\end{enumerate}
\end{theorem}
%When $G$ is discrete, Condition (2) comes for free. However, in our setup, we give a proof of this condition. 

To prove the above theorem, we need to modify Lemmas 4.7 and 4.4 of \cite{bowditch-relhyp} for locally compact groups. A graph $\mathcal R$ is said to be {\em 2-vertex-connected} if $\mathcal R$ is connected and $\mathcal R \setminus \{x\}$ is connected for every vertex $x$ of $\mathcal R$.

\begin{lemma}\label{2-vertex-connected graph}
    Suppose $\mathcal C$ is a connected graph such that $G$ acts on $\mathcal C$ with compact edge stabilizers, compactly generated vertex stabilizers, and a finite quotient. Then there is a 2-vertex-connected graph $\mathcal R$ such that $G$ acts on $\mathcal R$ with a finite quotient.
\end{lemma}
\begin{proof}
For $x\in V(\mathcal C)$, let $V_{\mathcal C}(x)$ denote the set of vertices of $\mathcal C$ adjacent to $x$. It follows that the $G$-stabilizer $G_x$ of $x$ acts on $V_{\mathcal C}(x)$ with compact vertex stabilizers and has a finite quotient. Suppose $G_x=\langle F \rangle$, where $F$ is a compact set in $G$. If $y \in V_{\mathcal C}(x)$, the map $G \to V(\mathcal C)$, given by $g \mapsto gy$, is continuous. Since $F$ is compact in $G$, the image of $F$ under this map, $Fy$, is compact in $V(\mathcal C)$. But $V(\mathcal C)$ has a discrete topology, hence $Fy$ is finite. Now, we define a new graph $H(x)$ with vertex set $V_{\mathcal C}(x)$, and the edge set is defined as follows. Fix orbit representatives $z_1,\cdots,z_k$ for $G_x\curvearrowright V_{\mathcal C}(x)$. For each $z_i$, join $z_i$ to every point in $Fz_i$ by an edge, and take the $G_x$-orbit of each such edge. Also, add a new edge between each pair of consecutive orbit representatives $z_i$,$z_{i+1}$ and take the $G_x$-orbit of each such edge. Next, we show that $H(x)$ is connected. Let $y,y'$ be any two vertices of $H(x)$. Then $y=gz_i$ and $y'=g'z_j$ for some $g,g' \in G_x$ and $i<j \in \{1,\cdots,k\}$. Since $G_x=\langle F \rangle$, $gz_i$ is joined to $g'z_i$ by a path tracing a word for $g^{-1}g'$ in $F$, and there is a path $g'z_i,g'z_{i+1},\cdots,g'z_j$ from $g'z_i$ to $g'z_j$. Therefore, $H(x)$ is connected. Also, it is $G_x$-invariant and $H(x)/G_x$ is finite. Pick one representative $x$ from each orbit of $V(\mathcal C)/G$ and construct $H(x)$. For any $x'=gx$, define $H(x'):=gH(x)$. Finally, define a graph $\mathcal R$ with $V(\mathcal R)=V(\mathcal C)$ and $E(\mathcal R)=E(\mathcal C) \cup_{x \in V(\mathcal C)} E(H(x))$. Then one can check that $\mathcal R$ is a 2-vertex-connected graph on which $G$ acts with a finite quotient. 
\end{proof}

\begin{lemma}\label{lemma:edge-finite}
    Suppose $\mathcal C$ is a connected graph such that $G$ acts on $\mathcal C$ with a finite quotient, such that vertex stabilizers are open and the intersection of two vertex stabilizers is compact. If $\mathcal I$ is a $G$-invariant collection of finite subgraphs of $\mathcal C$ with $\mathcal I/G$ finite, then $\mathcal I$ is edge-finite, i.e., $\{I \in \mathcal I:e \in E(I)\}$ is finite for each edge $e \in E(\mathcal C)$. 
\end{lemma}
\begin{proof}
    First we show that for any $I \in \mathcal I$, its $G$-stabilizer $G_I$ is open. Let $V(I)=\{v_1,\cdots,v_n\}$. Then $H:=\bigcap_{i=1}^nG_{v_i}$ is open. Since $H$ is a subgroup of $G_I$, $G_I$ is also open. Let $e \in E(\mathcal C)$ and $I \in \mathcal I$. Now if $x,y$ are endpoints of an edge $e$ in $\mathcal C$, $G_x \cap G_y$ is a subgroup of $G_e$ and $[G_e:G_x \cap G_y] \leq 2$. Since $G_x \cap G_y$ is compact, $G_e$ is also compact. We want to show that $\{gI:g \in G, e \in E(gI)\}$ is finite. Suppose $e \in E(gI)$ for some $g \in G$. Then there is an $f \in E(I)$ such that $e=gf$. For any other $g'$ with $g'f=e$, we have $g'g^{-1}e=e$. Therefore $g'g^{-1} \in G_e$, i.e., $g' \in G_eg$. Therefore all such $g'I$ lie in $\{hgI:h \in G_e\}$. Consider the action of $G_e$ on $\mathcal I$. The stabilizer of $gI$ under this action is $G_e \cap gG_Ig^{-1}$, which is open. Since $G_e$ is compact and $G_e \cap gG_Ig^{-1}$ is open, $[G_e:G_e \cap gG_Ig^{-1}]$ is finite. By the orbit-stabilizer theorem, $|\{hgI:h \in G_e\}|=[G_e:G_e \cap gG_Ig^{-1}]$, hence finite. Since $I$ contains finitely many edges,  $\{gI:g \in G, e \in E(gI)\}$ is finite. Since $\mathcal I/G$ is finite, we are done.
\end{proof}

{\em Proof of Theorem \ref{rhg-1}:} Since $G$ is hyperbolic relative to $\mathcal H$, $G$ admits a relative Cayley-Abels graph which is fine and hyperbolic. By Proposition \ref{existence of a cayley-abels graph with infinite degree vertices}, we can choose a Cayley-Abels graph $\mathcal C$ relative to the collection of non-compact subgroups in $\mathcal H$ such that each vertex of $\mathcal C$ has a non-compact stabilizer. From the definition of $\mathcal C$, $\mathcal C$ is connected, $G$-invariant, $\mathcal C/G$ is finite, each edge stabilizer is compact, and each vertex stabilizer is open and compactly generated. Then by Lemma \ref{2-vertex-connected graph}, there is a $2$-vertex-connected graph $\mathcal R$ with $V(\mathcal R)= V(\mathcal C)$ such that $G$ acts on $\mathcal R$ with a finite quotient. Since $\mathcal C$ is fine, using Lemma \ref{lemma:edge-finite} and a similar technique as in the proof of \cite[Lemma 4.5]{bowditch-relhyp}, we can show that $\mathcal R$ is also fine. Since $\mathcal C$ is hyperbolic and, by \cite[Lemma 4.2]{bowditch-relhyp}, $\mathcal C$ and $\mathcal R$ are quasiisometric, $\mathcal R$ is also hyperbolic. Since $\mathcal R$ is fine and hyperbolic, using a similar technique to the proof of \cite[Proposition 4.9]{bowditch-relhyp}, we can find a $G$-invariant 2-simplicial complex $\Sigma$ with vertex set $V(\mathcal R)$ such that $G$ acts on $\Sigma$ with compact edge stabilizers and a finite quotient. Following the discussion after Lemma 4.12 of \cite{bowditch-relhyp}, let $\mathcal R(\Sigma)$ be the space obtained by realizing each $2$-simplex of $\Sigma \setminus V(\mathcal R)$ as an ideal hyperbolic triangle and gluing these triangles together by isometry along their edges, with the same combinatorial pattern as $\Sigma$. Then by Theorem 3.7 and 3.8 of \cite{bowditch-relhyp}, $\mathcal R(\Sigma)$ is proper and hyperbolic. %Also, by Lemma 3.7 of \cite{bowditch-relhyp}, $\mathcal K(\Sigma)$ is proper. 
Since the $G$-stabilizers of $2$-simplices in $\mathcal R(\Sigma)$ are compact, it can be shown easily that the action of $G$ on $\mathcal R(\Sigma)$ is proper. This implies that $G$ acts on the Gromov boundary $\partial \mathcal R(\Sigma)$ of $\mathcal R(\Sigma)$ as a convergence group. In \cite[p.19]{bowditch-relhyp}, it is shown that there is a canonical embedding of $V(\mathcal R)$ in $\partial \mathcal R(\Sigma)$.

For $x\in V(\mathcal R)$, let $G_x$ be the $G$-stabilizer of $x$. Let $B(x,t)$ be the horoball centered at $x$ for some $t$ constructed by Bowditch in \cite[p.19]{bowditch-relhyp}. By construction of horoballs, every element of $G_x$ preserves $B(x,t)$. We now show that $G_x$ is a parabolic subgroup for $G\curvearrowright\partial\mathcal R(\Sigma)$. Let, if possible, $G_x$ contain a loxodromic element $g$, with fixed points $x$ and $y \neq x$. Then $\{g^n\}_n$ is a wandering sequence. Up to passing to a subsequence, we can assume that there are $a,b \in \partial \mathcal R(\Sigma)$ such that $g^n|_{\partial \mathcal R(\Sigma) \setminus \{a\}} \to b$ locally uniformly. Then  $(a,b)=(x,y)$ or $(a,b)=(y,x)$. Without loss of generality, suppose that $(a,b)=(x,y)$. Then for any $z \neq x,y$, $g^nz \to y$ and $g^{-n}z \to x$. Now $gB(x,t)= B(x,t)$. If $w \in B(x,t) \setminus \{x\}$, then $g^nw \in B(x,t)$ for every positive integer $n$. But $g^nw \to y \neq x$, a contradiction, since every sequence in $B(x,t)$ converging to a point of $\partial \mathcal R(\Sigma)$ converges to $x$ itself. Thus, $G_x$ does not contain a loxodromic element and hence, $G_x$ is a parabolic subgroup and $x$ is a parabolic point. Therefore, $V(\mathcal R)$ is a set of $G$-invariant parabolic points. By construction of the horoball $B(x,t)$ in \cite[p.19]{bowditch-relhyp}, the system of horoballs $\{B(x,t)\}$ is $G$-invariant, $2t$-separated and using the fact that $\Sigma/G$ is compact, it can be shown that $(\mathcal R(\Sigma) \setminus \bigcup_{x \in V(\mathcal R)}\mathrm{int}B(x,t))/G$ is compact. Hence, by the analog of \cite[Proposition 6.12]{bowditch-relhyp} in our setup, $V(\mathcal R)$ is the set of bounded parabolic points and the points of $(\partial \mathcal R(\Sigma)) \setminus V(\mathcal R)$ are conical limit points. \qed

\begin{theorem}\label{rhg-2}
    Let $G$ be a compactly generated locally compact group hyperbolic relative to a collection $\mathcal H$ in the sense of Definition \ref{defn-rel-hyp-convergence-groups}, i.e., $(G, \mathcal H)$ is a proper pair and $G$ admits a proper isometric action on a geodesic metric space $Z$ with the following properties:
    \begin{enumerate}
        \item $Z$ is proper and hyperbolic,
        \item every point of the boundary of $Z$ is either a conical limit point or a bounded parabolic point for the induced action of $G$,
        %\item $(\partial Z)_c \cap (\partial Z)_{bp}=\varnothing$,
        \item the elements of $\mathcal H$ and their conjugates are precisely the maximal parabolic subgroups for $G \curvearrowright \partial Z$.
    \end{enumerate}
    Then $G$ is hyperbolic relative to $\mathcal H$ in the sense of Definition \ref{definition-tdrh-1}.
\end{theorem}
 
\begin{proof}
    Note that every point of $\partial Z \setminus (\partial Z)_{bp}$ is a conical limit point. Since $\mathcal H$ is finite and, by Condition (3), the collection $\{gHg^{-1}:g \in G, H \in \mathcal H\}$ is the set of maximal parabolic subgroups, $(\partial Z)_{bp}/G$ is finite. Thus, by Lemma \ref{Pi is countable}, $(\partial Z)_{bp}$ is countable. Therefore, we can use the result analogous to \cite[Proposition 6.13]{bowditch-relhyp} to obtain an $r$-separated collection $\mathcal B=(B(p))_{p \in (\partial Z)_{bp}}$ of horoballs such that $Y(\mathcal B)/G$ is compact, where $Y(\mathcal B)=Z \setminus \bigcup_{p \in (\partial Z)_{bp}}\mathrm{int}B(p)$. Since $Z$ is proper, it can be seen easily that $\mathcal B$ is locally finite. Using the properness of the action of $G$ on $Z$, it can be shown that the system $\mathcal B$ is quasidense. Also, horoballs are quasiconvex \cite[p.29]{bowditch-relhyp}. Let $\mathcal L$ be a nerve of $\mathcal B$. Then by \cite[Proposition 7.8]{bowditch-relhyp}, $\mathcal L$ is fine and hyperbolic.  Since $Y(\mathcal B)/G$ is compact, $\mathcal L/G$ is finite \cite[p.44]{bowditch-relhyp}. Now by Proposition \ref{convergence action on bdry}, $G$ acts on $\partial Z$ as a convergence group. Then by Theorem \ref{theorem:maximal-parabolic-open-compactly-generated} and Condition (4), vertex stabilizers of $\mathcal L$ are open. Since, by Lemma \ref{intersection of max. par. subgroup}, the intersection of the stabilizers of the vertices of an edge is compact, the edge stabilizers are compact. Combining all these facts, we see that $\mathcal L$ is a Cayley-Abels graph of $G$ relative to the collection of the maximal parabolic subgroups of $G$, which is fine and hyperbolic. Therefore, $G$ is hyperbolic relative to $\mathcal H$ in the sense of Definition \ref{definition-tdrh-1}.   
\end{proof}
\begin{remark}
In \cite[Section 4]{combination-theorem}, for a compactly generated TDLC group $G$, we defined an augmented Cayley-Abels graph $X^h$ relative to a finite collection $\mathcal H$ of compactly generated open subgroups of $G$, and $G$ is hyperbolic relative to $\mathcal H$ if $X^h$ is Gromov hyperbolic. We also defined the Bowditch boundary of $G$ to be the Gromov boundary of $X^h$. By \cite[Theorem 4.12]{combination-theorem}, $G$ is hyperbolic relative to $\mathcal H$ in the sense of Definition \ref{definition-tdrh-1} if and only if $X^h$ is Gromov hyperbolic. Then, by Theorem \ref{rhg-1} and \ref{rhg-2}, we can conclude that Definition \ref{definition-tdrh-1}, \ref{defn-rel-hyp-convergence-groups} and \cite[Definition 4.5]{combination-theorem} are equivalent for compactly generated TDLC groups.
\end{remark}
%%%%%%%%%%%%%%%%%%%%%%%%%%%%%%%%%%%%%%%%%%%%%%%%%%%%%%%%%%%%%%%%%%%%%%%%%%%%%%%%%%%%%%%%%%%%%%%%%%%%%%%%%%%%%%%%%%%%%%%%%%%%%%%%%%%%%%%%%%%%%%%%%%%%%
\section{Proof of the main result}\label{section 6}
The main aim of this section is to prove the following:
\begin{mainthm1}
Suppose $G$ is a compactly generated locally compact group that acts on a non-empty perfect compact metrizable space $M$ as a geometrically finite convergence group. If the quotient of $M_{bp}$ by $G$ is finite, then $G$ is hyperbolic relative to the collection of maximal parabolic subgroups of $G$, and $M$ is $G$-equivariantly homeomorphic to the Bowditch boundary of $G$.
\end{mainthm1}

We want to construct a relative Cayley-Abels graph $ \mathcal S$ of $G$ which is fine and hyperbolic. By Proposition \ref{existence of annuli}, there exists a symmetric, $G$-invariant system of annuli $\mathcal A$ on $M$ satisfying $(A1),(A2),(A3)$ with $\Xi$ as the set of conical limit points and $M \setminus \Xi$ as the set of bounded parabolic points. We define $\mathcal S$ such that $V(\mathcal S)=M_{bp}$ and $x,y \in V(\mathcal S)$ are the endpoints of an edge in $E(\mathcal S)$ if and only if there is no $z \in M_{bp} \setminus \{x,y\}$ such that $\rho(x,z) < \rho(x,y)$ and $\rho(y,z) < \rho(x,y)$, where $\rho$ is the path hyperbolic quasimetric on $\Theta_3(M) \cup M_{bp}$ defined in Section \ref{section 4}. We take the path metric on $\mathcal S$ denoted by dist.

\begin{lemma}\label{prop. of S}
\begin{enumerate}
    \item There exists a constant $\xi > 0$ such that if $x,y$ are adjacent in $\mathcal S$ then $\rho(x,y) \leq \xi$.
    \item For all $r > 0$, if $\rho(x,y) \leq r$ where $x,y \in M_{bp}$, then dist $(x,y) \leq 2^r$.
    \item $\mathcal S$ is connected.
    \item  The inclusion $(M_{bp},\rho) \hookrightarrow (\mathcal S,\text{dist})$ is a quasiisometry.
    \item $\mathcal S / G$ is finite.
    \end{enumerate}
\end{lemma}
\begin{proof}
The proofs are similar to those of Lemma 7.2, Lemma 7.3, Lemma 7.4, Lemma 7.5, and Lemma 7.6 of \cite{yaman-relhyp}, respectively.
\end{proof}
Using a similar technique to the proofs of Lemma 4.1 and 4.2 of \cite{bowditch-cantor}, we prove the following proposition. Let $M^2$ be the space of ordered pairs with the product topology, and $\Theta_2(M)$ is the set of distinct ordered pairs of elements in $M$ with the subspace topology from $M^2$. For any distinct $p,q \in M_{bp}$, let $G_p$ and $G_q$ denote the stabilizers of $p$ and $q$, respectively. Since, by the hypothesis of Theorem \ref{main theorem}, $G$ acts as a convergence group on $M$, by Theorem \ref{theorem:maximal-parabolic-open-compactly-generated}, $G_p$ and $G_q$ are open. Since $p,q$ are bounded parabolic points, $G_p$ and $G_q$ are maximal parabolic subgroups. By Lemma \ref{intersection of max. par. subgroup}, $G_p \cap G_q$ is compact.
\begin{proposition}\label{S is fine}
 $\mathcal S$ is fine.
 \end{proposition}
 \begin{proof}
     Suppose $x,y$ are two distinct elements of $M_{bp}$. 

     \textit{Claim:} A sequence of pairwise distinct elements $\{(g_nx,g_ny)\}_n$, for $g_n \in G$, has no limit point in $\Theta_2(M)$.

     Suppose not. Then there is some $(a,b) \in \Theta_2(M)$ such that up to passing to a subsequence, $(g_nx,g_ny) \to (a,b)$. If a subsequence of $\{g_n\}_n$ lies in a compact subset of $ G$, then it converges to some $g \in G$. Then $g^{-1}g_n \to 1$ and since $G_x \cap G_y$ is open, $g^{-1}g_n \in G_x \cap G_y$ for all sufficiently large $n$. Hence $(g_nx,g_ny)=(gx,gy)$ for all sufficiently large $n$, a contradiction. Hence $\{g_n\}_n$ is wandering. By the convergence property, up to passing to a subsequence, there is some $p,q \in M$ such that $g_n|_{M \setminus \{p\}} \to q$ locally uniformly. If $x,y \neq p$, then $g_nx \to q$ and $g_ny \to q$, hence $a=b=q$, a contradiction. Therefore either $x=p$ or $y=p$. If $x=p$ and $y \neq p$, then $g_ny \to q$, which implies $b=q$. Then $g_nz \to b$ for all $x \neq z$, and $g_nx \to a$, which implies that $x$ is a conical limit point, a contradiction. Similarly, $y=p$ and $x \neq p$ imply that $y$ is a conical limit point, again a contradiction by Proposition \ref{proposition:bounded-parabolic-is-not-conical}. 

     Once we have the above claim, using a similar technique as in the proof of \cite[Lemma 4.2]{bowditch-cantor}, it follows that there are only finitely many orbits of circuits of length $n$ for any given $n$. Let $\beta_1, \cdots, \beta_m$ be the orbit representatives of circuits of length $n$ and $e \in E(\mathcal S)$ with endpoints $u,v$. Let a circuit $\beta$ of length $n$ contain $e$, where $\beta=g\beta_j$ for some $g \in G$ and $j \in \{1, \cdots, m\}$. Then $e=ge_0$ for some edge $e_0$ in $\beta_j$ with endpoints $u',v'$ such that $gu'=u$ and $gv'=v$. Denote $G_{u'} \cap G_{v'}$ by $H$. There are at most $2nm$ choices for $(j,(u',v'))$. Fix $g_0$ with $g_0e_0=e$. Then any $g$ with $ge_0=e$ will belong to $g_0H$. Therefore $\beta=g_0g' \beta_j$ for some $g' \in H$. Let $F= \bigcap_{w \in V(\beta_j)}G_w$, which is open. Then $[H: F \cap H]$ is finite, since $H$ is compact and $F \cap H$ is open. Now define a map $H/(F \cap H) \to H\beta_j$ by $k(F \cap H) \to k \beta_j$, $k \in H$. Since $F$ stabilizes $\beta_j$, this map is well-defined. Since this map is surjective, $|\{k \beta_j: k \in H\}| \leq [H: F \cap H]$, hence finite. Therefore, since there are finitely many choices for $(j,(u',v'))$, only finitely many circuits of length $n$ contain $e$. Hence $\mathcal S$ is fine, by \cite[Proposition 2.1]{bowditch-relhyp}.
     \end{proof}

\textbf{Proof of the first part of Theorem \ref{main theorem}:}
Let $\mathcal H$ be the set of vertex stabilizers of $\mathcal S$. Then $\mathcal H$ is exactly the set of maximal parabolic subgroups of $G$. The intersection of any two subgroups in $\mathcal H$ is compact. Hence, each edge stabilizer of $\mathcal S$ is compact. Since by hypothesis, $G$ acts on $M$ as a convergence group, each vertex stabilizer of $\mathcal S$ is compactly generated by Theorem \ref{theorem:maximal-parabolic-open-compactly-generated}. Also, the cell stabilizers are open and, by Lemma \ref{prop. of S}(5), $\mathcal S/G$ is finite. Therefore, we can see that $\mathcal S$ is a Cayley-Abels graph of $G$ relative to the collection $\mathcal H$. Since $(M_{bp}, \rho)$ is a hyperbolic quasimetric space by Lemma \ref{Mnc is quasidense}(2), and hyperbolicity is invariant under quasiisometry for quasimetric spaces, Lemma \ref{prop. of S}(4) shows that $(\mathcal S,\text{dist})$ is hyperbolic. By Proposition \ref{S is fine}, $\mathcal S$ is fine.  Hence $G$ is hyperbolic relative to $\mathcal H$ in the sense of Definition \ref{definition-tdrh-1}. By Theorem \ref{rhg-1}, we can now conclude that $G$ is hyperbolic relative to $\mathcal H$ in the sense of Definition \ref{defn-rel-hyp-convergence-groups}.\qed 
%%%%%%%%%%%%%%%%%%%%%%%%%%%%%%%%%%%%%%%%%%%%%%%%%%%%%%%%%%%%%%%%%%%%%%%%%%%%%%%%%%%%%%%%%%%%%%%%%%%%%%%%%%%%%%%%%%%%%%%%%%%%%%%%%%%%%%%%%%%%%%%%%%%%%%%%%%%%%%%%%%%%%%%
\subsection{The Bowditch boundary of $G$}
 This section aims to prove the remaining part of Theorem \ref{main theorem}, i.e., $M$ is $G$-equivariantly homeomorphic to the Bowditch boundary of $G$. We start here with a different notion of Bowditch boundary of a locally compact relatively hyperbolic group $G$, which is defined in the same way as by Bowditch in \cite{bowditch-relhyp}. For a fine hyperbolic graph $(\mathcal K$,dist), Bowditch defined $\Delta(\mathcal K):=V(\mathcal K) \cup \partial \mathcal K$, where $\partial \mathcal K$ is the Gromov boundary of $\mathcal K$. 

\textbf{Topology on $\Delta(\mathcal K$):}\label{topology on fine hyp. graph}
For each $a \in \Delta(\mathcal K)$ and a finite set $A$ of $V(\mathcal K)$  not containing $a$, define $M(a,A)$ to be the set of points $b \in \Delta(\mathcal K)$ such that there is at least one geodesic $\alpha$ from $a$ to $b$ that does not meet $A$. Define a set $U \subseteq \Delta(\mathcal K)$ to be open if for all $a \in U$, there is a finite subset $A \subseteq V(\mathcal K)$ that does not contain $a$ such that $M(a,A) \subseteq U$. Bowditch showed that the collection $\{M_{(\lambda,\epsilon)}(a,A)\}_A$, the set of points $b \in \Delta(\mathcal K)$
such that there is at least one $(\lambda,\epsilon)$–quasigeodesic arc $\alpha$ from $a$ to $b$ that does not meet $A$, where $A$ ranges over all finite subsets of $V(\mathcal K)$, forms a basis for the topology about $a$. 

Let $\Delta_{\infty}(\mathcal K):=V_{\infty}(\mathcal K) \cup \partial \mathcal K$, where $V_{\infty}(\mathcal K)$ is the set of infinite degree vertices of $\mathcal K$. We take the subspace topology on $\Delta_{\infty}(\mathcal K)$. Then we have the following lemma:

\begin{lemma}\label{Delta K and Delta L homeo.}
    Let $\mathcal K$ and $\mathcal L$ be any two relative Cayley-Abels graphs of $(G,\mathcal H)$. Then $\Delta_{\infty} \mathcal K$ and $\Delta_{\infty} \mathcal L$ are homeomorphic.
\end{lemma}
\begin{proof}
    Since $\mathcal K$ and $\mathcal L$ are relative Cayley-Abels graphs of $G$, there are $G$-invariant bijections from $V_{\infty}(\mathcal K)$ and  $V_{\infty}(\mathcal L)$ to $G/\mathcal H_{\infty}$, by Lemma 6.3 of \cite{arora-pedroja}. Therefore there is a $G$-invariant bijection between $V_{\infty}(\mathcal K)$ and  $V_{\infty}(\mathcal L)$, which implies that $\mathcal K$ and $\mathcal L$ are quasiisometric, by Corollary 5.4 of \cite{arora-pedroja}. Then $\partial \mathcal K$ and $\partial \mathcal L$ are homeomorphic. So we get a natural identification $\phi$ of $\Delta \mathcal K$ and $\Delta \mathcal L$. Let $b \in M(a,A)$ for some $a \in \mathcal K$ and a finite set $A \subseteq V_{\infty}(\mathcal K)$. Therefore, there exists a geodesic $\alpha$ from $a$ to $b$ that does not meet $A$. Then $\phi(\alpha)$ is a quasigeodesic from $\phi(a)$ to $\phi(b)$ that does not meet $\phi(A)$. Since $\phi$ is a quasiisometry, $\phi(A)$ is finite. Hence $\phi(M(a,A)) \subseteq M_{\lambda,\epsilon}(\phi(a),\phi(A))$, for $\lambda, \epsilon$ depending on $\phi$. Therefore $\phi$ is continuous on $\mathcal K$. Since $\Delta \mathcal K$ is compact by  \cite[Proposition 8.6]{bowditch-relhyp} and the finite degree vertices of $\mathcal K$ are isolated points of $\Delta \mathcal K$, $\Delta_{\infty}\mathcal K$ is also compact. Since $\Delta \mathcal L$ is Hausdorff by \cite[ Lemma 8.4]{bowditch-relhyp}, $\Delta_{\infty}\mathcal L$ is Hausdorff. Therefore $\phi$ is a homeomorphism.
\end{proof}

Now, by the hypotheses of Theorem \ref{main theorem}, $M$ is a metrizable compact Hausdorff topological space, and $G$ is a compactly generated locally compact convergence group acting on $M$ such that the action is geometrically finite. Also, the quotient of $M_{bp}$ by $G$ is finite, and the stabilizer of each point of $M_{bp}$ is open and compactly generated by Theorem \ref{theorem:maximal-parabolic-open-compactly-generated}. By Theorem \ref{main theorem}, $G$ is hyperbolic relative to the set of its maximal parabolic subgroups corresponding to the points of $M_{bp}$, say $\mathcal H$.
Let $(\mathcal S,$dist) be the Cayley-Abels graph of $G$ relative to $\mathcal H$ constructed above. Then $V_{\infty}(\mathcal S)= V(\mathcal S)= M_{bp}$, and therefore $\Delta_{\infty} \mathcal S=\Delta \mathcal S$. %defines the boundary $\delta (G,\mathcal H)$ of $(G,\mathcal H)$. 
\begin{lemma}
    Suppose that $\{x_n\}_n$, $\{y_n\}_n$ are two sequences of points of $M_{bp}$ with the properties that $x_n, y_n$ are adjacent in $\mathcal S$ for all $n$ and $y_n \neq y_m$ for all $n \neq m$. If $x_n \to x$ and $y_n \to y$ in $M$, then $x = y$.
\end{lemma}
\begin{proof}
     Since $\mathcal S/G$ is finite by Lemma \ref{prop. of S}, $E(\mathcal S)/G$ is finite. Since $x_n$ and $y_n$ are adjacent in $\mathcal K$ with $y_n \neq y_m$ for all $n \neq m$, after passing to a subsequence, there exist two distinct points $x_0, y_0$ in $M_{bp}$ and an infinite sequence $\{g_n\}_n$, such that $x_n= g_nx_0$ and $y_n= g_ny_0$ for all $n$. Since there is a bijection from $Gx_0$ to $G/Stab_G(x_0)$ given by $gx_0 \mapsto gStab_G(x_0)$, the infinite sequence $\{g_nx_0\}_n$ gives an infinite sequence of pairwise distinct coset representatives of $Stab_G(x_0)$ in $G$, that is $\{g_n\}_n$ itself. Since by Theorem \ref{theorem:maximal-parabolic-open-compactly-generated} $Stab_G(x_0)$ is open, $\{g_n\}_n$ is wandering by Lemma \ref{coset rep. of open subgroup is wandering}. The rest of the proof follows similarly as in \cite[Lemma 8.8]{yaman-relhyp}.
\end{proof}
\begin{remark}
    Once we have the above lemma, since $M_{bp}$ is countable by Lemma \ref{Pi is countable}, we can prove the following proposition using a similar technique to Yaman's proof of \cite[Proposition 8.2]{yaman-relhyp}. We use the notation $\mathcal S$ for the Cayley-Abels graph obtained in the proof of 1st part of Theorem \ref{main theorem} instead of $\mathcal K$.
\end{remark}

\begin{proposition}\label{M homeo. to Delta S}
    There is a $G$-equivariant homeomorphism, $\Psi$, from $\Delta_{\infty} \mathcal S$ to $M$ where $M$ is considered with its given topology.
\end{proposition}

{\bf Proof of the remaining part of Theorem \ref{main theorem}.} Since $G$ is hyperbolic relative to $\mathcal H$, by Theorem \ref{rhg-1}, $G$ admits a geometrically finite action on the Gromov boundary $\partial Z$ of a proper hyperbolic space $(Z,d)$. By the analog of \cite[Proposition 6.11]{bowditch-relhyp}, we can find a sufficiently separated system of horoballs $(B(p))_{p \in (\partial Z)_{bp}}$, which is quasidense since $(\partial Z)_{bp} \neq \varnothing$. Let $\mathcal L$ be a nerve of $(B(p))_{p \in (\partial Z)_{bp}}$. Then by \cite[Proposition 9.1]{bowditch-relhyp}, there is a $G$-equivariant homeomorphism from $\Delta \mathcal L$ to $\partial Z$ which fixes $(\partial Z)_{bp}$. Following the proof of Theorem \ref{rhg-2}, we can see that $\mathcal L$ is a Cayley-Abels graph of $G$ relative to $\mathcal H$. The vertices of $\mathcal L$ are the points of $(\partial Z)_{bp}$, which have non-compact stabilizers. Therefore each vertex of $\mathcal L$ has infinite degree by \cite[Lemma 3.7]{arora-pedroja}, and thus $\Delta \mathcal L=\Delta_{\infty}\mathcal L$. Since $\Delta \mathcal S$ and $\Delta \mathcal L$ are homeomorphic by Lemma \ref{Delta K and Delta L homeo.}, by Proposition \ref{M homeo. to Delta S}, $M$ is homeomorphic to $\partial Z$.     \qed

%%%%%%%%%%%%%%%%%%%%%%%%%%%%%%%%%%%%%%%%%%%%%%%%%%%%%%%%%%%%%%%%%%%%%%%%%%%%%%%%%%%%%%%%%%%%%%%%%%%%%%%%%%%%%%%%%%%%%%%%%%%%%
\section{An application to a combination theorem for locally compact relatively hyperbolic groups}\label{section 7}
The goal of this section is to give a proof of Theorem \ref{theorem:acyl-combination-theorem}. First, we collect the required terminology.
\subsection{Graphs of topological groups}\label{subsection:graphs-of-top-groups}
In geometric group theory, the notion of graphs of groups is classical. One is referred to Serre's book on trees \cite{serre-trees} for a detailed account of definitions and results.
\begin{definition}\label{definition-graphs-of-groups}
Let $\mathcal Z$ be a graph. A {\em graph of topological groups} $(\mathcal G,\mathcal Z)$ over $\mathcal Z$ consists of the following data:
\begin{enumerate}
    \item[{$(1)$}] For each $v\in V(\mathcal Z)$, there is a topological group $G_v$ called the {\em vertex group}.
    \item[{$(2)$}] For each $e\in E(\mathcal Z)$, there is a topological group $G_e$ called the {\em edge group.}
    \item[{$(3)$}] For each edge $e\in E(\mathcal Z)$ with vertices $v$ and $w$, there are open topological embeddings $G_e\to G_v$ and $G_e\to G_w.$
\end{enumerate}
\end{definition}
We denote the fundamental group of the graph of groups $(\mathcal G,\mathcal Z)$ by $\pi_1(\mathcal G,\mathcal Z)$.
The next proposition shows that there is a canonical topology on $\pi_1(\mathcal G,\mathcal Z).$ Throughout the section, we will assume that the edge groups are non-compact.
\begin{proposition}\textup{\cite[Proposition 8.B.9 and Proposition 8.B.10]{cornulier-harpe-book-metric-geometry}}\label{proposition-topology-graphs-of-groups}
There is a unique topology on $\pi_1(\mathcal G,\mathcal Z)$ such that the inclusion map $G_v\to \pi_1(\mathcal G,\mathcal Z)$ is an open topological embedding. Moreover, we have the following:
\begin{enumerate}
\item[{$(1)$}] If the edge groups of $(\mathcal G,\mathcal Z)$ are locally compact, then $\pi_1(\mathcal G,\mathcal Z)$ is locally compact.

\item[{$(2)$}] If the vertex groups of $(\mathcal G,\mathcal Z)$ are compactly generated, then $\pi_1(\mathcal G,\mathcal Z)$ is compactly generated.
\end{enumerate}
\end{proposition}

In particular, if $\mathcal Z$ is an interval, $\pi_1(\mathcal G,\mathcal Z)$ is the amalgamated free product. If $\mathcal Z$ is a simple loop, then $\pi_1(\mathcal G,\mathcal Z)$ is an HNN extension. The following is a natural analog of an acylindrical action introduced by Sela \cite{sela-acylindrical} for graphs of topological groups.

\begin{definition}
    Let $(\mathcal G,\mathcal Z)$ be a graph of topological groups whose fundamental group and Bass--Serre tree are $\Gamma$ and $T$, respectively. For $k\geq 0$, we say that the action of $\Gamma$ on $T$ is {\em $k$-acylindrical} if the pointwise stabilizer of any geodesic segment of length greater than $k$ in $T$ is compact. The action of $\Gamma$ on $T$ is said to be {\em acylindrical} if it is $k$-acylindrical for some $k$. 
\end{definition}

{\bf Notation:} We denote by $T$ the Bass--Serre tree of a graph of topological groups. For $v\in V(T)$, we denote by $G_v$ the $G$-stabilizer of $v$. Similarly, for $e\in E(T)$, $G_e$ denotes the $G$-stabilizer of $e$.
%%%%%%%%%%%%%%%%%%%%%%%%%%%%%%%%%%%%%%%%%%%%%%%%%%%%%%%%%%%%%%%%%%%%%%%%%%%%%%%%%%%%%%%%%%%%%%%%%%%%%%%%%%%%%%%%%%%%
\subsection{Relative quasiconvexity} The notion of relatively quasiconvex subgroups of a discrete relatively hyperbolic group was introduced by Dahmani \cite{dahmani-comb}. Later, Hruska \cite{hru-rel} gave several equivalent definitions of relative quasiconvexity. We analogously define the notion of relative quasiconvexity for locally compact relatively hyperbolic groups. 
\begin{definition}\label{defn:rel-qc}
    Let $(G,\mathcal P)$ be a locally compact relatively hyperbolic group and $H$ be a compactly generated closed subgroup of $G$. We say that $H$ is {\em relatively quasiconvex} if $H$ acts geometrically finitely on a compact Hausdorff space $Y$ such that the $H$-quotient of $Y_{bp}$ is finite and $Y$ is $H$-equivariantly homeomorphic to the limit set $\Lambda_H\subseteq \partial_{rel}G$. 
    
    The subgroup $H$ is said to be {\em full relatively quasiconvex} if $H$ is relatively quasiconvex, and, for any infinite sequence $\{g_n\}_n$ in distinct left cosets of $H$ in $G$, $\bigcap g_n\Lambda_H=\varnothing$.
\end{definition}

\begin{lemma} \label{lemma:rel-qc-implies-rel-hyp} The group $H$ is hyperbolic relative to the stabilizers of bounded parabolic points for $H\curvearrowright Y$, which are the intersection of $H$ and maximal parabolic subgroups for $G\curvearrowright \partial_{rel} G$.
\end{lemma}
\begin{proof}
This follows from Theorem \ref{main theorem} and the statement about maximal parabolic subgroups follows from the definition of maximal parabolic subgroups.
\end{proof}
\begin{lemma}\label{lemma:finite-index-of-intersection-with-parabolic}
    Let $H$ be a full relatively quasiconvex subgroup of $G$. Then, for each parabolic subgroup $P$ of $G$, either $H\cap P$ is compact, or it has finite index in $P$.
\end{lemma}
\begin{proof}
    If $H\cap P$ is non-compact, then, by Lemma \ref{lemma:limit-set-emptyiff-noncompact}, the limit set $\Lambda_{H\cap P}$ is non-empty. By Lemma \ref{lemma:limit-set-of-parabolic-singleton}, it follows that $\Lambda_{H\cap P}=\{p\}$, where $p$ is the unique fix point of $P$. Now the second condition of the definition of full relative quasiconvexity of $H$ implies that $[P:H\cap P]<\infty$.
\end{proof}

The following is an adaptation of \cite[Proposition 1.8]{dahmani-comb} in our context.
\begin{proposition}\label{proposition-uniform-conv-of-sequenc-of-limit-set}
    Let $(G,\mathcal P)$ be a locally compact relatively hyperbolic group and let $H$ be an open relatively quasiconvex subgroup of $G$. Let $\{g_n\}_n$ be a sequence of elements in distinct left cosets of $H$ in $G$. Then, there exists a subsequence $\{g_{n_k}\}_k$ of $\{g_n\}_n$ such that $\{g_{n_k}\Lambda_H\}_n$ converges uniformly to a point.
\end{proposition}
To prove this proposition, we need the following lemma, which is an analog of \cite[Lemma 1.9]{dahmani-comb}. Once we have this lemma, the rest of the proof follows similarly to the proof of \cite[Proposition 1.8]{dahmani-comb}.
\begin{lemma}
     Let $B(\Lambda_H)$ be the union of all the bi-infinite geodesics between points of $\Lambda_H$ in $X$, and $p \in B(\Lambda_H)$. For all $n$, let $h_n \in H$ be such that $d(h_np,g_n^{-1} p)$ is minimal among the distances $d(hp,g_n^{-1} p), h \in H$. Then the sequence $\{d(h_np,g_n^{-1} p)\}_n$ tends to infinity.
\end{lemma}
\begin{proof}
    Suppose not. Then there is a subsequence of $\{d(h_np,g_n^{-1} p)\}_n$ bounded by a number $N$. Therefore for infinitely many $n$, $d(p,g_nh_np) \leq N$. Since the action is proper, the set $F_N=\{g \in G: d(p,gp) \leq N\}$ is relatively compact. Now, $g_nh_n \in F_N \subseteq \overline{F_N}$ and $\overline{F_N}$ is compact. Since $H$ is open, $G/H$ is discrete and therefore the image of $\overline{F_N}$ in $G/H$ is finite. Note that $g_nH=g_nh_nH$ belongs to the image of $\overline{F_N}$. Since $G/H$ is finite, we get a contradiction, as all the $g_n$ are in distinct left cosets of $H$.
\end{proof}

The next lemma is an analog of \cite[Proposition 1.10]{dahmani-comb}. Using Lemma \ref{lemma:finite-index-of-intersection-with-parabolic} and Proposition \ref{proposition-uniform-conv-of-sequenc-of-limit-set}, the proof of this lemma is similar to Proposition 1.10 of \cite{dahmani-comb}. Thus, we skip its proof.
\begin{lemma}[Limit set intersection of full relatively quasiconvex subgroups]\label{lemma:limit-set-intersection-full-qc}
    Let $H,K$ be full relatively quasiconvex subgroups of a locally compact relatively hyperbolic group $(G,\mathcal P)$. Then, $H\cap K$ is full relatively quasiconvex and $\Lambda_{H\cap K}=\Lambda_H\cap \Lambda_K$.                                        \qed
\end{lemma}

%%%%%%%%%%%%%%%%%%%%%%%%%%%%%%%%%%%%%%%%%%%%%%%%%%%%%%%%%%%%%%%%%%%%%%%%%%%%%%%%%%%%%%%%%%%%%%%%%%%%%%%%%%%%%%%%%%%%%%%%%%%%%%%%%%%%%%%%%%%%%%%%%%%%%%%%%%%%%%%%%%%%%%%%%%%%%%%%%%%%%%%%%%%%%%%%%%%%%%%%%%%%%%%%%%%%%%%%%%%
\subsection{Dahmani's construction of the candidate space}
Let $\Gamma$ be the fundamental group of the graph of groups $(\mathcal G,\mathcal Z)$ satisfying all the conditions of Theorem \ref{theorem:acyl-combination-theorem}. By Lemma \ref{lemma:rel-qc-implies-rel-hyp}, each edge group $G_e$ of $(\mathcal G,\mathcal{Z})$ is relatively hyperbolic. Also, for each edge $e$ of $T$ joining $v$ and $w$, there is a topological embedding from the Bowditch boundary of $G_e$ to the Bowditch boundaries of $G_v$ and $G_w$. For each $v\in V(T)$, we denote by $X_v$ the Bowditch boundary of $G_v$. Similarly, for each edge $e\in E(T)$, we denote by $X_e$ the Bowditch boundary of $G_e$. Suppose the action of $\Gamma$ on $T$ is $k$-acylindrical for some $k\geq 0$.

Let $\tau$ be a subtree of $T$ such that $\tau$ is a fundamental domain of $T$, i.e $G.\tau =T$. Let $V(\tau)$ denote the set of vertices of $\tau$. For each vertex $v\in V(\tau)$, the group $G_v$ acts geometrically finitely on $X_v$. We set $\Omega$ to be $\Gamma \times(\bigsqcup_{v\in V(\tau)}X_v)$ quotiented by the natural relation
$$(g_1,x_1) = (g_2,x_2) \text{ if }  \exists v\in V(\tau), x_i\in X_v,g_2^{-1}g_1 \in G_v, (g_2^{-1}g_1)x_1 =x_2 \text{ for } i=1,2.$$

Thus, $\Omega$ is the disjoint union of the Bowditch boundaries of the stabilizers of the vertices of $T$. Also, for each $v\in V(\tau)$, the space $X_v$ naturally embeds in $\Omega$ as the image of $\{1\}\times X_v$. Hence, we identify it with its image. The group $\Gamma$ naturally acts on the left on $\Omega$. For $g\in\Gamma $, $gX_v$ is the compact metrizable space on which the vertex stabilizer $G_{gv}$ acts geometrically finitely. Each edge allows us to glue together the Bowditch boundaries of the adjacent vertex stabilizers along the limit set of the stabilizer of the edge. By our assumption, each edge group is embedded as a full relatively quasiconvex subgroup in the adjacent vertex groups. Let $e$ = $(v_1,v_2)$ be the edge in $\tau$. Then, by our assumption, there exist $G_e$-equivariant embeddings $f_{e,v_i}:X_e \to X_{v_i}$ for $i=1,2$. Similar maps are defined by translating the edges in $T\setminus \tau$. Next, we define an equivalence relation $\sim$ on $\Omega$ that is the transitive closure of the following: 

Let $v$ and $v'$ be vertices of $T$. The points $x \in X_v$ and $x' \in X_{v'}$ are equivalent in $\Omega$ if there is an edge $e$ between $v$ and $v'$ and a point $x_e \in X_e$ satisfying $x = f_{e,v}(x_e)$ and $x' = f_{e,v'}(x_e)$ simultaneously. Let $\Omega/_{\sim}$ be the quotient under this relation and let $\pi:\Omega \to \Omega/_{\sim}$ be the quotient map. We denote an equivalence class $[x]$ of an element $x\in \Omega$ by $x$ itself. Let $\partial T$ be the (visual) boundary of the tree. We define $X$ as a set: 
$$X = \partial T \sqcup (\Omega/_{\sim})$$
 
\begin{definition}[Domain]\label{domain}
	For each $x \in \Omega/_{\sim}$, we denote the {\em domain} of $x$ by $D(x)$ and define $D(x):= \{v\in V(T) : x\in \pi(X_v)\}$. For $\xi\in\partial T$, the domain of $\xi$ is defined to be $\{\xi\}$ itself.
\end{definition}
The proof of the following proposition is along the same line as the proof of \cite[Proposition 2.2]{dahmani-comb} with the appropriate modification.
\begin{proposition}\label{prop:domians-uniformly-bounded}
  (1)  For each $x\in \Omega/_\sim$, $D(x)$ is a locally finite uniformly bounded subtree of $T$.

  (2) For $\Gamma$ as in Theorem \ref{theorem:acyl-combination-theorem}(2) and $x\in \Omega/_{\sim}$, the $D(x)$ is uniformly bounded (in this case $D(x)$ may not be locally finite). 

  In any case, the quotient of $D(x)$ by the stabilizer of $x$ is finite, and the intersection of two distinct domains is finite.
\end{proposition}
\begin{proof}
    (1) We show that the pointwise stabilizer of a finite subtree of $D(x)$ is non-compact. In fact, we show that if $\{v_1,\cdots,v_n\}$ is a set of vertices of a finite subtree of $D(x)$, then there exists a subgroup $H$ of $\Gamma$ which is embedded in $G_{v_i}$ as a full relatively quasiconvex subgroup and $x\in \Lambda_H.$ We prove it by induction on $n$. If $n=1$, then we can take $H$ to be equal to $G_{v_i}$. Suppose it is true for any finite subtree of $D(x)$ with fewer than $n$ vertices. Up to reindexing, let $v_n$ be the vertex of the subtree of valence $1$, and let $v_{n-1}$ be the vertex adjacent to $v_n$ on the edge $e$. Then, by inductive hypothesis, for $1\leq i\leq n-1$, let $H_{n-1}$ be the subgroup embedded in $G_{v_i}$ as a full relatively quasiconvex subgroup and $x\in \Lambda_{H_{n-1}}$. Since $v_n\in D(x)$, $x\in \Lambda_{G_e}.$ This implies that $x\in \Lambda_{H_{n-1}}\cap \Lambda_{G_e}$ and thus, by Proposition \ref{lemma:limit-set-intersection-full-qc}, $x\in \Lambda_{H_{n-1}\cap G_e}$. Taking $H=H_{n-1}\cap G_e$ and Lemma \ref{lemma:limit-set-emptyiff-noncompact} give us the desired result. Now, since the pointwise stabilizer of every finite subtree of $D(x)$ is non-compact, the diameter of $D(x)$ is bounded above by $k$, the acylindricity constant. Let $v$ be a vertex in $D(x)$. Suppose $\{e_n\}_n$ is an infinite sequence of edges in $D(x)$ adjacent to $v$. Then, up to passing to a subsequence, there exists an edge $e\in D(x)$ and a sequence $\{g_n\}_n$ in $G_v$ such that $x\in g_n\Lambda_{G_e}$. Then, by the second condition of full relative quasiconvexity, we get a contradiction. This implies that $D(x)$ is locally finite and hence $D(x)$ is finite, and the last assertion of the proposition follows. 

    (2) If $x\notin \partial X_e$ for $e\in E(T)$ then $D(x)$ is a singleton and there is nothing to prove. Suppose $x\in X_e$ for some $e\in E(T)$. Let $v$ and $w$ be the adjacent vertices of $e$ such that $G_w$ is a conjugate of $A$. Since $G_e$ is parabolic in the adjacent vertex groups, $\Lambda_{G_e}=\{x\}$ by Lemma \ref{lemma:limit-set-of-parabolic-singleton}. It follows that $D(x)=\{w\}\cup link(w)$, where $link(w)$ denotes the set of vertices adjacent to $w$. Thus, the diameter of $D(x)$ is bounded above by $2$, and any two distinct domains intersect only in a vertex. Since $G_w$ acts transitively on the set of vertices adjacent to $w$, the quotient of $D(x)$ by the stabilizer of $x$ is finite. 
\end{proof}

\subsection{Topology on $X$} We define a family $\{W_n(x)\}_{n\in \mathbb{N},x\in X}$ of subsets of $X$, which generates a topology on $X$. For a vertex $v\in T$ and an open subset $U$ of $X_v$, we define the subtree $T_{v,U}$ of $T$ as $$T_{v,U}:=\{w\in V(T) : X_e\cap U\neq \emptyset\}$$ 
where $e$ is the first edge of the geodesic $[v,w]\subset T$. For each vertex $v$ in $T$, let us choose $\mathcal B_v$, a countable basis of open neighborhoods of $X_v$. Without loss of generality, we can assume that, for all $v$, the collection of open subsets $\mathcal B_v$ contains $X_v$. Let $x\in\Omega/_\sim$ and let $D(x) = \{v_1,v_2,\dots\} = \{v_i\}_{i\in I\subset \mathbb{N}}$. For each $i\in I$, let $U_i$ be an element of $\mathcal B_{v_i}$ containing $x$ such that, for all but finitely many indices $i\in I, U_i=X_{v_i}$. We define the set $W_{(U_i)_{i\in I}}(x)$ as 
$$W_{(U_i)_{i\in I}}(x):=A \cup B\cup C$$
where $A,B,C$ are defined as follows.

{\em Description of $A, B, C$ in words:} The set $A$ is the collection of all points in the intersection of boundaries of the subtrees $T_{v_i, U_i}$. Note that $\partial (\bigcap_{i\in I}T_{v_i,U_i})=\bigcap_{i\in I}\partial T_{v_i,U_i}$. The set $B$ is the collection of all points that lie outside $\bigcup_{i\in I}X_{v_i}$ in $\Omega/_\sim$ and the domains of such points lie inside $\bigcap_{i\in I}T_{v_i,U_i}$. The set $C$ contains all elements in $\bigcup_{i\in I}X_{v_i}$ that belong to $\bigcap_{j\in J\subseteq I}U_j$ for some $J\subseteq I$.

In notations $A,B,C$ are defined as follows:
\begin{align*}
	A &= \bigcap_{i\in I} \partial T_{v_i,U_i} \\
	B &= \{y \in (\Omega/_\sim)\setminus(\bigcup_{i\in I}X_{v_i}):D(y) \subset \bigcap_{i\in I}T_{v_i,U_i}\}\\
	C &=\{y \in \bigcup_{i\in I}X_{v_i}: y\in\bigcap_{j\in J}U_j \text{ for some }J\subseteq I\}
\end{align*}

Observe that $A$, $B$, and $C$ are disjoint subsets of $X$. Next, we define neighborhoods around the points of $\partial T$. Let $\eta\in \partial T$ and fix a base point $v_0$ in $T$. Firstly, we define the subtree $T_m(\eta)$ as: $$T_m(\eta):=\{w\in V(T): l([v_0,w]\cap [v_0,\eta))>m\}$$ We set $$W_m(\eta):= \{\zeta \in X | D(\zeta) \subset\overline{T_m(\eta)}\}$$ where $\overline{T_m(\eta)}$ denotes the closure of $T_m(\eta)$ in $T\sqcup\partial T$. This definition does not depend on the choice of base point $v_0$, up to shifting the indices.

\begin{remark}
	The set $W_{(U_i)_{i\in I}}(x)$ is completely defined by the data of the domain of $x$, the data of a finite subset $L$ of $I$, and the data of an element of $\mathcal B_{v_l}$ for each index $l\in L$. Therefore, there are only countably many different sets  $W_{(U_i)_{i\in I}}(x)$, for $x\in \Omega/_{\sim}$, and $U_i\in \mathcal B_{v_i}, v_i\in D(x)$. For each $x$, we choose an arbitrary order and denote it by $W_m(x)$.
\end{remark}

Consider the smallest topology $\mathcal T$ on $X$ such that the family of sets $\{W_n(x):x\in X, n\in\mathbb{N}\}$ are open subsets of $X$. The proof of the following lemma follows from the proof of the lemmas in \cite[Subsection 2.4]{dahmani-comb}. The proof that $(X,\mathcal T)$ is compact is similar to that of \cite[Theorem 2.10]{dahmani-comb}. The only difference is that, in his proof, Dahmani used \cite[Proposition 1.8]{dahmani-comb}, and we can use Proposition \ref{proposition-uniform-conv-of-sequenc-of-limit-set} in place of that proposition. Thus, we skip its proof.
\begin{lemma}\label{lemma:avoiding an edge}
    We have the following.
    \begin{enumerate}
    \item Let $x\in X$ and let $e$ be an edge of $T$ such that at least one vertex of $e$ is not in $D(x)$. Then, there exists $W_n(x)$ such that $X_e\cap W_n(x)=\emptyset$.
        \item The family of sets $\{W_n(x): n\in \mathbb{N} \text{ and }x\in X\}$ forms a basis for the topology $\mathcal T$ on $X$.
        \item $(X,\mathcal T)$ is a second countable Hausdorff regular space.
        \item $(X,\mathcal T)$ is compact.
    \end{enumerate}
\end{lemma}
 It follows from the previous lemma that the topology $\mathcal T$ on $X$ is metrizable. Also, from the definition of neighborhood on $X$, we see that every point of $X$ is a limit point, and hence it is a perfect space.

\subsection{Proof of Theorem \ref{theorem:acyl-combination-theorem}.}
 
We start here with the following useful lemma. On the Bass--Serre tree, we denote the metric by $d_T$.

\begin{lemma}\label{dist infinite implies wandering}
    Let $\{g_n\}_n$ be a sequence in $\Gamma$. If for some (hence any) vertex $v_0 \in T$, $d_T(v_0,g_nv_0) \to \infty$, then $\{g_n\}_n$ is wandering.
\end{lemma}
\begin{proof}
    Let, if possible, $\{g_n\}_n$ be not wandering. Then, there is a compact set $F \subseteq \Gamma$ such that $g_n \in F$ for all sufficiently large $n$. Since $G_{v_0}$ is open in $\Gamma$ and $F$ is compact in $\Gamma$, finitely many cosets of $G_{v_0}$ cover $F$, i.e. $F \subseteq \bigcup_{i=1}^k h_iG_{v_0}$, $h_i \in \Gamma$. Then, for each $g_n \in F$, $g_n= h_ig$ for $i \in \{1, \cdots, k\}$ and some $g \in G_{v_0}$. Therefore, $d_T(v_0,g_nv_0)= d_T(v_0,h_igv_0)= d_T(v_0,h_iv_0)$, which is finite, for all sufficiently large $n$. This is a contradiction, and hence $\{g_n\}_n$ is wandering. 
\end{proof}

\begin{remark}
    To prove Theorem \ref{theorem:acyl-combination-theorem}, we need to modify the statement of Lemma 3.2 of \cite{dahmani-comb}, which is Lemma \ref{lemma 3.2 of dahmani} below. The proof of this lemma is similar to that of Lemma 3.2 of \cite{dahmani-comb}. Since, by Lemma \ref{lemma:avoiding an edge}(4), $X$ is compact, an analog of Lemma 3.1 of \cite{dahmani-comb} holds similarly for a sequence $\{g_n\}_n$ in our setting, and by Lemma \ref{dist infinite implies wandering}, $\{g_n\}_n$ is wandering. We can also prove an analog of Lemma 3.4 of \cite{dahmani-comb} using the analog of \cite[Lemma 3.1]{dahmani-comb}. An analog of Lemma 3.5 of \cite{dahmani-comb} will be proved below, which is Lemma \ref{image of a conical pt. is conical}. 
\end{remark} 

\begin{lemma}\label{lemma 3.2 of dahmani}
    Let $\{g_n\}_n$ be a wandering sequence in $\Gamma$, and assume that for some (hence any) vertex $v_0$, the sequence $\{g_nv_0\}_n$ is bounded in $T$. Then there exists a subsequence $\{g_{n_k}\}_k$, a vertex $v$, a point $\zeta \in X_v$, and another point $\zeta' \in  \Omega/_{\sim}$, such that $g_{n_k}|_{X \setminus \{\zeta'\}} \to \zeta$ locally uniformly.                                                             \qed
\end{lemma}
\begin{lemma}\label{image of a conical pt. is conical}
    Every point in $\Omega /_\sim$ which is the image by $\pi$ of a conical limit point in the boundary of a vertex stabilizer is a conical limit point for $\Gamma$.
\end{lemma}
\begin{proof}
    Let $v$ be a vertex in $T$ and let $x$ be a conical limit point in $X_v$. By \cite[Lemma 2.1]{dahmani-comb}, $X_v$ is embedded in $X$. Then, by the definition of a conical limit point, it is easy to see that $x$ is a conical limit point of $X$.
\end{proof}   

The proof of the following lemma follows similarly from the proof of Lemma 3.6 of \cite{dahmani-comb}.

\begin{lemma}\label{lemma:image-og-bdd-parabolic-is-bdd-parabolic}
    Every point in $\Omega/_\sim$ which is an image by $\pi$ of a bounded parabolic
point in a vertex stabilizer’s boundary is bounded parabolic for $\Gamma\curvearrowright M$.           \qed
\end{lemma}

%%%%%%%%%%%%%%%%%%%%%%%%%%%%%%%%%%%%%%%%%%%%%%%%%%%%%%%%%%%%%%%%%%%%%%%%%%%%%%%%%%%%%%%%%%%%%%%%%%%%%%%%%%%%%%%%%%%
{\em Proof of Theorem \ref{theorem:acyl-combination-theorem}:}
By the analog of Lemma 3.1 of \cite{dahmani-comb} and Lemma \ref{lemma 3.2 of dahmani}, $\Gamma$ acts as a convergence group on $X$, which is a perfect compact metrizable space. Also, from the above discussion, we see that the action of $\Gamma$ on $X$ is geometrically finite and the quotient of $X_{bp}$ by $\Gamma$ is finite. Hence, by Theorem \ref{main theorem}, we are done.              \qed

\vspace{.2cm}

We end the paper with the following example.
\begin{example}
    (1) Let $G$ be a discrete group hyperbolic relative to $\{\mathcal P\}$. Let $C$ be a compact non-discrete group. Then, with the product topology, $G \times C$ is a non-discrete group. Since $G$ is relatively hyperbolic, it acts on its Bowditch boundary $\partial_{rel}G$ as a geometrically finite convergence group. Then there is a natural convergence action of $G \times C$ on $\partial_{rel}G$, given by $(g,c)\xi= g \xi, g \in G, c \in C$ and $\xi \in \partial_{rel}G$. Let $\xi$ be a conical limit point for $G \curvearrowright \partial_{rel}G$. Then there is a sequence $\{g_n\}_n$ in $G$ and $a \neq b \in \partial_{rel}G$ such that $g_n \xi \to a$ and $g_n \eta \to b$ for $\eta \neq \xi$. Therefore for any sequence $\{c_n\}$ in $C$, $(g_n,c_n) \xi \to a$ and $(g_n,c_n) \eta \to b$ for $\eta \neq \xi$. Hence $\xi$ is a conical limit point for $G \times C \curvearrowright \partial_{rel}G$.
    We can also show that a bounded parabolic point for $G \curvearrowright \partial_{rel}G$ is a bounded parabolic point for $G \times C \curvearrowright \partial_{rel}G$. Therefore, $G \times C$ acts on $\partial_{rel}G$ as a geometrically finite convergence group and hence $G \times C$ is hyperbolic relative to $\{P\times C:P\in\mathcal P\}$ by Theorem \ref{main theorem}. Now, suppose $H$ is a relatively quasiconvex subgroup of $G$. Then $H$ acts on a compact space $Y$ as a geometrically finite convergence group with $Y$ equivariantly homeomorphic to $\Lambda_H$. As shown above, $H \times C$ acts on $Y$ as a geometrically finite convergence group. It can be shown easily that $\Lambda_{H \times C}= \Lambda_H$ for $G\curvearrowright\partial_{rel}G$. Hence, $Y$ is equivariantly homeomorphic to $\Lambda_{H \times C}$. Therefore, $H \times C$ is relatively quasiconvex in $G \times C$.

(2) Let $A$ and $B$ are discrete groups hyperbolic relative to $\mathcal P_A$ and $\mathcal P_B$, respectively. Let $C$ be a non-discrete compact group. Then, by (1), $A\times C$ and $B\times C$ are hyperbolic relative to $\mathcal P_A^C:=\{P\times C:P\in \mathcal P_A\}$ and $\mathcal P_B^C:=\{Q\times C:Q\in \mathcal P_B\}$, respectively. Let $H<G$ such that $H$ is isomorphic to a subgroup of $P\in\mathcal P_A$ and $Q\in\mathcal P_B$. Consider the amalgamated free product $G=A\times C\ast_{H\times C}B\times C$. Then, by Theorem \ref{theorem:acyl-combination-theorem} and writing $G$ in a different manner, we have that $G$ is hyperbolic relative to $\mathcal P_A^C\setminus\{P\times C\}\cup \mathcal P_B^C\setminus\{Q\times C\}\cup\{P\times C\ast_{H\times C}Q\times C\}.$
\end{example}
%%%%%%%%%%%%%%%%%%%%%%%%%%%%%%%%%%%%%%%%%%%%%%%%%%%%%%%%%%%%%%%%%%%%%%%%%%%%%%%%%%%%%%%%%%%%%%%%%%%%%%%%%%%%%%%%%%%%%%%%%%%%%%%%%%%%%%%%%%

\bibliography{rp}
\bibliographystyle{amsalpha}
\end{document}